%% file: MCF_adaptive.tex
\documentclass[hidelinks,onefignum,onetabnum]{siamart250211}

\input{ex_shared}

\ifpdf
\hypersetup{
  pdftitle={A Curvature-Adaptive Parametric Finite Element Scheme for Mean Curvature Flow Based on the Onsager Variational Principle},
  pdfauthor={Yihe Liu, Xiaoping Wang, and Xianmin Xu}
}
\fi

\RequirePackage{xcolor}
\usepackage[caption=false]{subfig}
\usepackage{graphicx}
\usepackage{tikz}
\usetikzlibrary{arrows.meta}
\usepackage{placeins}
\usepackage{epstopdf}
\usepackage[leqno]{cases}
\usepackage{bm}

\usepackage{jabbrv}
\newif\ifabbreviatejournals
\abbreviatejournalstrue 
\DefineSpuriousJournalWord{on}
\DefineJournalException{Computer-Aided Design}{Comput.-Aided Des.}
\DefineJournalException{Graphical Models}{Graph. Models}
\DefineJournalException{Journal of Differential Geometry}{J. Differential Geom.}
\DefineJournalException{Mathematics of Computation}{Math. Comp.}
\DefineJournalException{Mathematical Models and Methods in Applied Sciences}{Math. Models Methods Appl. Sci.}
\DefineJournalException{IMA Journal of Numerical Analysis}{IMA J. Numer. Anal.}
\DefineJournalException{Japan Journal of Industrial and Applied Mathematics}{Jpn. J. Ind. Appl. Math.}
\DefineJournalException{Multiscale Modeling \& Simulation}{Multiscale Model. Simul.}
\DefineJournalException{Pitman Research Notes in Mathematics Series}{Pitman Research Notes in Mathematics Series}
\ifabbreviatejournals\else
  \renewcommand{\JournalTitle}[1]{#1}
\fi

\renewcommand{\figurename}{Figure}
\renewcommand{\tablename}{Table}
\def\x{\bm{x}}

\DeclareMathAlphabet{\mathdutchcal}{U}{dutchcal}{m}{n}
\SetMathAlphabet{\mathdutchcal}{bold}{U}{dutchcal}{b}{n}

\begin{document}

\maketitle

\begin{abstract}
Mean curvature flow describes curvature-driven interface motion and has many applications in science and engineering. In this work, we present a novel variational framework for parametric finite element methods for mean curvature flow using the Onsager principle. We present a unified derivation of the well-known Dziuk and BGN schemes. The derivation leads to a direct proof of the energy stability of both schemes. Moreover, we derive a new linear scheme that naturally places more vertices in regions of large curvature magnitude. We present a rigorous analysis of this curvature-adaptive property by studying the equidistribution of the turning angles. We also prove the well-posedness and unconditional energy stability of the scheme. Numerical examples demonstrate the  accuracy, efficiency, and curvature adaptivity of the scheme, as well as its ability to maintain an ordered mesh even at very small time steps.

\end{abstract}



\section{Introduction}

Mean curvature flow describes the  evolution of an interface whose normal velocity is proportional to its mean curvature. The mathematical model first appeared in materials science, when Mullins studied curvature-driven grain-boundary motion in 1956~\cite{Mullins1956} and surface evolution by evaporation and condensation during thermal grooving in 1957~\cite{Mullins1957}. The model has a wide range of applications, including image restoration~\cite{AlvarezLionsMorel1992}, antiphase domain coarsening in alloys~\cite{AllenCahn1979}, and the description of interface motion in certain reaction--diffusion systems~\cite{RubinsteinSternbergKeller1989}.

Numerical methods for mean curvature flow have attracted considerable interest over the past several decades. In 1991, Dziuk introduced the first parametric finite element method (PFEM) for mean curvature flow, based on solving a diffusion equation for the position vector of the evolving interface~\cite{dziuk1990algorithm}. Dziuk's PFEM has also been extended to solve surface diffusion flow~\cite{bansch2005finite}, Willmore flow~\cite{dziuk2008computational}, and Helfrich flow~\cite{BONITO20103171}. For curves, Dziuk established convergence of the semidiscrete scheme~\cite{Dziuk1994Convergence}. For the fully discrete scheme, Li established error estimates with higher-order finite elements~\cite{Li2020Dziuk}, while Ye and Cui proved optimal $H^1$ error estimates with piecewise linear elements~\cite{YeCui2021Dziuk}. For closed surfaces, Li proved convergence of the semidiscrete scheme with finite elements of degree at least six~\cite{BaiLi2023DziukErratum,Li2021DziukSurfaces}. Bai and Li subsequently established convergence of the fully discrete scheme with finite elements of degree at least three using projected-distance estimates~\cite{BaiLi2024ProjectedDistance}. 

However, the standard Dziuk scheme may suffer from mesh distortion during evolution~\cite{Barrett2008OnTP}. To improve mesh quality, several approaches have been developed to control vertex distribution. In 1995, Deckelnick and Dziuk introduced an artificial tangential velocity to obtain a nondegenerate parabolic formulation for mean curvature flow of curves. They also established error estimates for the corresponding semidiscrete scheme~\cite{deckelnick1995approximation}. In 2017, Elliott and Fritz used the DeTurck trick to construct a family of reparametrized schemes that includes the Deckelnick--Dziuk scheme as a special case. They established semidiscrete error estimates using Schauder's fixed-point theorem~\cite{m2017approximations}. Recently, Liu and Xu derived an energy-dissipating semidiscrete scheme for mean curvature flow using the Onsager principle. To improve mesh quality, they introduced a penalty term into the discrete energy~\cite{CSIAM-AM-6-63}.

One of the most popular parametric finite element methods that improve mesh quality is the so-called BGN scheme developed by Barrett, Garcke, and Nürnberg in 2007~\cite{Barrett2007OnTV,Barrett2008OnTP}. It is based on a mixed weak formulation that prescribes the normal velocity without specifying the tangential velocity. Its finite element discretization implicitly determines tangential nodal motion that promotes edge-length equidistribution for curves, as shown by the associated semidiscrete scheme~\cite{barrett2020parametric}. The BGN method has also been applied to surface diffusion~\cite{BARRETT2007441}, Willmore flow~\cite{barrett2008parametric}, and anisotropic geometric flows~\cite{barrett2008numerical}. Recently, Garcke et~al. extended the piecewise linear BGN method to higher-order isoparametric finite elements in space~\cite{GarckeNurnbergPraetoriusZhang2025}. Jiang, Su, and Zhang developed higher-order time discretizations of BGN-based PFEMs for geometric flows~\cite{jiang2024second,jiang2024stable}.  Rao and Li established fully discrete convergence of the BGN scheme for curves using tangential stability analysis~\cite{Rao2026ClassicalBGN} and backward error analysis~\cite{Li2026OriginalBGN}, respectively. For closed surfaces, Li proved convergence of a fully discrete isoparametric BGN scheme with finite elements of degree at least six~\cite{Li2026IsoparametricBGN}.

Nevertheless, the BGN method may suffer from mesh deterioration at very small time steps. Duan and Li addressed this issue by prescribing tangential motion through harmonic maps from a fixed reference surface to the evolving surface~\cite{DuanLi2024}. Gao et~al. suggested that this difficulty arises because the curvature equation of the BGN scheme no longer determines the tangential velocity as the time step tends to zero. They developed a BGN--MDR method to incorporate tangential motion based on minimal deformation rate, with numerical experiments showing improved mesh quality at very small time steps~\cite{GaoGarckeLiTang2026}.

Edge-length equidistribution does not specifically concentrate vertices in regions of large curvature magnitude. For curve evolution, \v{S}ev\v{c}ovi\v{c} and Yazaki designed a curvature-adjusted tangential velocity using a prescribed curvature-dependent weighting function~\cite{SevcovicYazaki2011}. Mackenzie et~al. used an auxiliary tangential mesh equation with a curvature-based monitor function to redistribute vertices along the evolving curve~\cite{MackenzieNolanRowlattInsall2019}. However, these methods require suitable choices of the weighting or monitor function and the associated redistribution parameters to achieve effective mesh redistribution.

In this paper, we use the Onsager principle to derive a linear fully discrete scheme for mean curvature flow that naturally places more vertices in regions of large curvature magnitude. The scheme combines a quadratic approximation of the discrete interface energy with a mass-lumped dissipation. We prove existence and uniqueness of its solution and establish unconditional energy stability. For the associated semidiscrete scheme, we prove that a measure of turning-angle nonuniformity decreases strictly unless all turning angles are equal, and that equal turning angles are preserved once attained. These properties show that the scheme promotes turning-angle equidistribution. Since each turning angle is the product of the local average edge length and the discrete curvature, this angular equalization favors a denser vertex distribution in regions of large curvature magnitude. We therefore call the method the \emph{curvature-adaptive scheme}. We also rederive the Dziuk and BGN schemes within the Onsager framework, providing a unified variational interpretation of these two methods. Numerical experiments demonstrate the second-order spatial accuracy of the curvature-adaptive scheme. Compared with the BGN scheme, the curvature-adaptive scheme yields much smaller spatial errors for the same number of vertices, allowing a prescribed accuracy to be achieved with fewer vertices. It also maintains an ordered mesh even at very small time steps.

The main contributions of the work are as follows. 
We present a variational framework for the mean curvature flow via the Onsager principle, by which we naturally derive the Dziuk scheme, the BGN scheme, and a new scheme with good curvature adaptivity. We prove the well-posedness and the unconditional energy stability of the new scheme. Furthermore, we analyze the curvature-adaptive property of the scheme by carefully studying the equidistribution of turning angles. Finally, numerical comparisons with the BGN scheme show that the curvature-adaptive scheme yields smaller geometric errors and maintains an ordered mesh even at very small time steps.
For simplicity of presentation, we focus on the mean curvature flow of plane curves, which is often referred to as curve-shortening flow in the literature. The numerical scheme can be straightforwardly generalized to the evolution of surfaces. 

The remainder of this paper is organized as follows. In Section~2, we use the Onsager principle to derive two equivalent formulations of mean curvature flow. In Section~3, we introduce an approximation of  the interface energy and establish some key properties. In Section~4, we derive the Dziuk and BGN schemes using the Onsager principle and provide alternative proofs of their energy stability. In Section~5, we construct the fully discrete curvature-adaptive scheme and prove existence and uniqueness of the solution and unconditional energy stability of the scheme. In  Section~6, we analyze the turning-angle equalization mechanism of the scheme, which promotes a denser vertex distribution in regions of large curvature magnitude. Section~7 demonstrates numerically that the scheme yields smaller spatial errors than the BGN scheme and maintains an ordered mesh even at very small time steps. Section~8 concludes the paper.

\section{The Onsager Principle and Mean Curvature Flow}

We first briefly introduce the Onsager principle, followed by some necessary  notation and geometric identities. We then use this variational principle to derive two different formulations of mean curvature flow.

\subsection{The Onsager variational principle}

The Onsager variational principle was proposed by Lars Onsager in 1931~\cite{Onsager1931,Onsager1931a}. It is a fundamental principle for irreversible thermodynamic processes in statistical physics. It describes the transition of a dissipative physical system from a nonequilibrium state to equilibrium~\cite{DoiSoft}. 

The principle can be described as follows. Let $u(x,t)$ denote the state of a dissipative system and $\dot{u}$ its time derivative. A dissipation functional $\Phi(\dot{u})$ is introduced to characterize the energy dissipation in the system. Meanwhile, the free energy of the system is denoted by $\mathcal{E}(u)$ and the rate of change of the energy is given by $\dot{\mathcal{E}}(u;\dot{u})$. The Rayleighian functional is defined as follows:
\begin{equation} 
	\mathcal{R}(u;\dot{u})=\Phi(\dot{u})+\dot{\mathcal{E}}(u;\dot{u}).
\end{equation}
According to the Onsager principle, the evolution equation of an over-damped dissipative system can be derived by minimizing $\mathcal{R}$ with respect to $\dot{u}$:
\begin{equation}
	\min_{\dot{u}\in V}\ \mathcal{R}(u;\dot{u}),
\end{equation}
where $V$ is a proper admissible function space for $\dot{u}$.

The Onsager principle can be used to derive mathematical models in many  thermodynamic systems~\cite{Doi2015,QiaoXuYangZhang2026TwoPhase,ZhangXu2022}. Furthermore, it can also be used to derive reduced models or discrete methods for complicated systems~\cite{ChenLiuXu2025Onsager,Xu2023MovingFEM}.

\subsection{Geometric notation and identities}

To  derive the equation for mean curvature flow using the Onsager principle, we first introduce some notation and geometric identities. Let $\Gamma(t)$ be a smooth simple closed curve in $\mathbb{R}^2$ for any given time $t\in [0,T]$. Let $\mathbb I=\mathbb R/\mathbb Z$. We can introduce a regular parametrization $\x(\cdot,t): \mathbb{I}\to \Gamma(t)$, so that
\begin{equation*}
	\Gamma(t)=\{ \x (\rho,t)| \rho\in \mathbb I\}.
\end{equation*}
We assume that the parametrization is counterclockwise. When $\Gamma(t)$ evolves with time, the velocity of a point on $\Gamma(t)$ is calculated by
\begin{equation*}
	\bm{v}\bigl(\x(\rho,t),t\bigr)=\partial_t\x(\rho,t), \qquad (\rho,t)\in\mathbb I\times[0,T].
\end{equation*}
Let $s$ denote the arc length parameter on $\Gamma(t)$, satisfying $	\partial_s=|\partial_\rho\x|^{-1}\partial_\rho$.  Then we simply have
\begin{equation*}
	\qquad \bm{\tau}=\partial_s\x,
\end{equation*}
where $\bm{\tau}(\x,t)$ is the unit tangent vector. Let $\bm{n}(\x,t)$ denote the outward unit normal vector on $\Gamma(t)$ and $\kappa(\x,t)$ denote the curvature of $\Gamma(t)$. Then we have the geometric identity:
\begin{equation} \label{eq:curvature}
	\kappa\bm{n}=-\partial_{ss}\x.
\end{equation}
We also introduce a space--time manifold as $G_T:=\bigcup_{t\in[0,T]}\left(\Gamma(t)\times\{t\}\right).$ For a $C^1$ function $f$ defined in a neighborhood of $G_T$, the standard transport formula~\cite[Theorem~32]{barrett2020parametric} reads
\begin{equation} \label{eq:transport}
	\begin{aligned}
		\frac{\text{d}}{\text{d}t}\int_{\Gamma(t)}f\,\text{d}s &=\int_{\Gamma(t)}\left(\frac{\text{d}f}{\text{d}t}+f\nabla_s\cdot\bm{v}\right)\text{d}s\\
		&=\int_{\Gamma(t)}\left(\frac{\partial f}{\partial t}+v_n\bm{n}\cdot\nabla f+f\kappa v_n\right)\text{d}s.
	\end{aligned}
\end{equation}
Here $\mathrm{d}f/\mathrm{d}t$ denotes the material derivative of $f$ along the motion, and $v_n=\bm{v}\cdot\bm{n}$ is the normal component of the velocity.

\subsection{Derivation of mean curvature flow using the Onsager principle}

We now derive two different formulations of mean curvature flow using the Onsager principle.

Suppose the interface energy which drives the evolution of $\Gamma(t)$ is proportional to its length. For simplicity, we assume that the energy density is one so that the interface energy is given by
\begin{equation} \label{eq:energy}
	\mathcal E(t):=\int_{\Gamma(t)}\mathrm ds=|\Gamma(t)|.
\end{equation}
Here the length $|\Gamma(t)|$ denotes the one-dimensional Hausdorff measure of $\Gamma(t)$. Applying the transport formula~\eqref{eq:transport} with $f=1$ gives
\begin{equation} \label{eq:energy-rate}
	\dot{\mathcal E}(t)=\frac{\text{d}}{\text{d}t}\int_{\Gamma(t)}1 \,\text{d}s=\int_{\Gamma(t)}\kappa v_n\,\mathrm ds=\left(\kappa\bm{n},\bm{v}\right)_{\Gamma(t)}.
\end{equation}

To use the Onsager principle, we need to introduce a dissipation functional. We consider two different forms of the dissipation functional, which lead to two different formulations of mean curvature flow. First, we  assume that the dissipation functional depends on the full velocity,
\begin{equation} \label{eq:full-dissipation}
	\Phi_{\mathrm{f}}(t):=\frac12\left(\bm{v},\bm{v}\right)_{\Gamma(t)}.
\end{equation}
Here $(\cdot,\cdot)_{\Gamma(t)}$ and $\|\cdot\|_{\Gamma(t)}$ denote the standard $L^2$ inner product and the $L^2$  norm on $\Gamma(t)$, respectively. Then the corresponding Rayleighian functional is defined by
\begin{equation*}
	\mathcal R_{\mathrm{f}}:=\Phi_{\mathrm{f}}+\dot{\mathcal E}
	=\frac12\left(\bm{v},\bm{v}\right)_{\Gamma(t)}
	+\left(\kappa\bm{n},\bm{v}\right)_{\Gamma(t)}.
\end{equation*}
According to the Onsager principle, we minimize $\mathcal R_{\mathrm{f}}$ with respect to $\bm{v}\in(L^2(\Gamma(t)))^2$:
\begin{equation*}
	\min_{\bm{v}\in(L^2(\Gamma(t)))^2}\ \mathcal R_{\mathrm{f}}.
\end{equation*}
Since the Rayleighian functional is strictly convex and quadratic with respect to $\bm{v}$, the minimizer can be given by the corresponding Euler--Lagrange equation, which is
\begin{equation} \label{eq:mcf-vector}
	\bm{v}=-\kappa\bm{n}, \qquad\text{on }\Gamma(t).
\end{equation}
This gives a formulation of mean curvature flow.

Second, suppose that the dissipation functional depends only on the normal component of the velocity,
\begin{equation} \label{eq:normal-dissipation}
	\Phi_{\mathrm n}(t):=\frac12\left(v_n,v_n\right)_{\Gamma(t)}.
\end{equation}
Using the same energy~\eqref{eq:energy}, we have an alternative Rayleighian functional given by
\begin{equation*}
	\mathcal R_{\mathrm n}
	:=\Phi_{\mathrm n}+\dot{\mathcal E}
	=\frac12\left(v_n,v_n\right)_{\Gamma(t)}
	+\left(\kappa,v_n\right)_{\Gamma(t)}.
\end{equation*}
Applying the Onsager principle again, we minimize $\mathcal R_{\mathrm n}$ with respect to $v_n\in L^2(\Gamma(t))$, i.e.
\begin{equation*}
	\min_{v_n\in L^2(\Gamma(t))}\ \mathcal R_{\mathrm n}.
\end{equation*}
This leads to
\begin{equation} \label{eq:mcf-normal}
	v_n=-\kappa, \qquad\text{on }\Gamma(t).
\end{equation}
Notice that the normal component of the velocity determines the geometric evolution of the interface, whereas the tangential component only changes its parametrization. Thus, Eq.~\eqref{eq:mcf-normal} gives a geometrically equivalent formulation of mean curvature flow in terms of the normal velocity.

\section{Approximation of the Energy Functional in PFEM spaces}

To derive the parametric finite element methods for mean curvature flow using the Onsager principle, we briefly introduce the finite element spaces. Moreover, we present an approximation of the interface energy in the finite element space and prove some key properties.

\subsection{Parametric finite element spaces}\label{sec:pfem-spaces}

Let $\Gamma_h\subset\mathbb R^2$ be an approximation of the smooth curve $\Gamma$. We assume it is a simple closed polygonal curve with vertices $\{\bm{q}_j\}_{j=1}^{N}$   ordered counterclockwise. Using the periodic convention $\bm{q}_{N+1}=\bm{q}_1$, we denote the $j$-th edge of $\Gamma_h$ as
\begin{equation*}
	\sigma_j:=\left\{(1-\mu)\bm{q}_j+\mu\bm{q}_{j+1}:\mu\in[0,1]\right\}, \qquad j=1,\ldots,N.
\end{equation*}
We always assume the length $|\sigma_j|>0$ for $j=1,\ldots,N$. The corresponding partition of $\Gamma_h$ is given by
\begin{equation*}
	\mathcal T_h:=\{\sigma_j\}_{j=1}^{N}, \quad \hbox{so that }\quad \Gamma_h=\bigcup_{\sigma_j\in\mathcal T_h}\sigma_j.
\end{equation*}
The scalar and vector-valued piecewise linear conforming finite element spaces on $\Gamma_h$ are defined by
\begin{equation*}
	\begin{aligned}
		V(\Gamma_h)&=\left\{\chi\in C(\Gamma_h):\chi|_{\sigma_j}\text{ is affine for }j=1,\ldots,N\right\},\\
		\underline V(\Gamma_h)&=\left(V(\Gamma_h)\right)^2.
	\end{aligned}
\end{equation*}
Let $\{\phi_i^{\Gamma_h}\}_{i=1}^{N}$ denote the standard nodal basis functions of $V(\Gamma_h)$, satisfying $\phi_i^{\Gamma_h}(\bm{q}_j)=\delta_{ij}$ for $i,j=1,\ldots,N$. For $u_h,w_h\in L^2(\Gamma_h)$, we define the inner product and induced norm as
\begin{equation*}
	(u_h,w_h)_{\Gamma_h}:=\sum_{j=1}^{N}\int_{\sigma_j}u_h\cdot w_h\,\text{d}s, \qquad \|u_h\|_{\Gamma_h}:=(u_h,u_h)_{\Gamma_h}^{1/2}.
\end{equation*}
Notice that on each edge $\sigma_j$ we have $\mathrm ds=|\sigma_j|\,\mathrm d\mu$. 

For functions $u_h$ and $w_h$ that are affine on each segment $\sigma_j$ but may have jumps at the vertices, we define the mass-lumped inner product by
\begin{equation} \label{eq:lumped-product}
	(u_h,w_h)_{\Gamma_h}^{h}:=\frac12\sum_{j=1}^{N}|\sigma_j|\left(\left.(u_h\cdot w_h)\right|_{\sigma_j}(\bm{q}_j)+\left.(u_h\cdot w_h)\right|_{\sigma_j}(\bm{q}_{j+1})\right).
\end{equation}
The corresponding norm is
\begin{equation*}
	\|u_h\|_{\Gamma_h}^{h}:=\bigl((u_h,u_h)_{\Gamma_h}^{h}\bigr)^{1/2}.
\end{equation*}
The $L^2$ and mass-lumped inner products are used componentwise for vector- and matrix-valued functions.

\subsection{Approximation of the interface energy in a time interval}

In order to derive a fully discrete finite element scheme, we partition the time interval $[0,T]$ as
\begin{equation*}
	0=t_0<t_1<\cdots<t_M=T, \qquad \Delta t_m=t_{m+1}-t_m.
\end{equation*}
At time $t_m$, let $\Gamma_h^m$ be the polygonal approximation of $\Gamma(t_m)$, with vertices $\{\bm{q}_j^m\}_{j=1}^{N}$ and spatial mesh $\mathcal T_h^m$ defined in Section~\ref{sec:pfem-spaces}. We assume that the polygonal curves remain simple and closed, with nonzero edge lengths, throughout the evolution.

\begin{figure}[htbp]
    \centering
    \begin{minipage}[c]{0.40\linewidth}
        \centering
        \subfloat[{$\Gamma_h^m $}]{%
          \includegraphics[width=\linewidth]{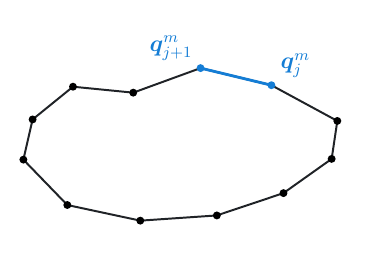}}
    \end{minipage}
    \begin{minipage}[c]{0.10\linewidth}
        \centering
        \begin{tikzpicture}[baseline=-0.5ex]
            \draw[-{Computer Modern Rightarrow[length=3.5pt,width=4.5pt]},line width=0.7862pt]
                (0,0) -- node[midway,above,inner sep=1pt] {$\bm{Y}_h$} (34.15392pt,0);
        \end{tikzpicture}
    \end{minipage}
    \begin{minipage}[c]{0.40\linewidth}
        \centering
        \subfloat[{$\bm{Y}_h(\Gamma_h^m)$}]{%
          \includegraphics[width=\linewidth]{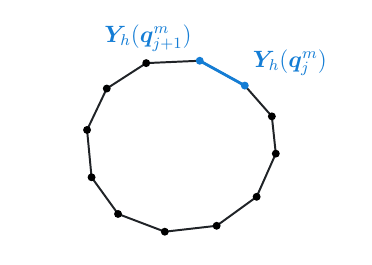}}
    \end{minipage}
    \caption{Image under a piecewise affine mapping $\bm{Y}_h:\Gamma_h^m\to\mathbb R^2$. When $\bm{Y}_h=\bm{X}_h^{m+1}$, the image $\bm{Y}_h(\Gamma_h^m)$ is the polygon $\Gamma_h^{m+1}$.}
    \label{fig:energy-map}
\end{figure}

For a given function $\bm{Y}_h\in\underline V(\Gamma_h^m)$, we assume it maps $\Gamma_h^m$ to a polygonal curve, as shown in Fig.~\ref{fig:energy-map}. The interface energy corresponding to $\bm{Y}_h(\Gamma_h^m)$ is defined as
\begin{equation} \label{eq:length-energy}
	\mathcal E_h^m(\bm{Y}_h)
	:=\int_{\Gamma_h^m}|\partial_s\bm{Y}_h|\,\mathrm ds
	=\left(|\partial_s\bm{Y}_h|,1\right)_{\Gamma_h^m}.
\end{equation} 
In particular, we represent $\Gamma_h^{m+1}$ as the image of $\Gamma_h^m$ under a mapping $\bm{X}_h^{m+1}\in\underline V(\Gamma_h^m)$, i.e., $\Gamma_h^{m+1}=\bm{X}_h^{m+1}(\Gamma_h^m)$. Then we have
\begin{equation*}
	\mathcal E_h^m(\bm{X}_h^{m+1})=|\Gamma_h^{m+1}|, \quad \hbox{and} \quad
	\mathcal E_h^m(\bm{\mathrm{id}})=|\Gamma_h^m|,
\end{equation*}
\begingroup
\setlength{\emergencystretch}{1em}
where $\bm{\mathrm{id}}(\bm{p})=\bm{p}$ is the identity map on $\Gamma_h^m$, with nodal representation $\bm{\mathrm{id}}=\sum_{j=1}^{N}\bm{q}_j^m\phi_j^{\Gamma_h^m}$. The derivative of the identity map with respect to arc length, $\bm{\tau}_h^m=\partial_s\bm{\mathrm{id}}$, is the piecewise constant unit tangent vector to $\Gamma_h^m$.
\par
\endgroup

Notice that the interface energy $\mathcal E_h^m$ is an irrational functional with respect to $\bm{Y}_h$. We will derive  a nonlinear numerical scheme if we use it directly. To derive a linear scheme,  we introduce a quadratic approximation $\widetilde{\mathcal E}_h^m$ of the interface energy $\mathcal E_h^m$ as follows:
\begin{equation} \label{eq:approx-energy}
	\widetilde{\mathcal E}_h^m(\bm{Y}_h)
	:=\frac12\mathcal E_h^m(\bm{\mathrm{id}})
	+\frac12\left(\partial_s\bm{Y}_h,\partial_s\bm{Y}_h\right)_{\Gamma_h^m}.
\end{equation}
The quadratic structure of $\widetilde{\mathcal E}_h^m$ yields a first variation that is linear in $\bm{Y}_h$, allowing linear schemes to be derived using the Onsager principle.

The following lemma presents the main properties of the approximate discrete energy.
\begin{lemma}
\label{lem:energy-bound}
The approximate discrete energy $\widetilde{\mathcal E}_h^m$ defined by~\eqref{eq:approx-energy} satisfies the following properties.
 \begin{itemize}
	 \item[(i).] The approximate discrete energy $\widetilde{\mathcal E}_h^m$ is equal to the interface energy $\mathcal E_h^m$ when $\bm{Y}_h=\bm{\mathrm{id}}$, i.e.
	 \begin{equation*}
		\widetilde{\mathcal E}_h^m(\bm{\mathrm{id}})=\mathcal E_h^m(\bm{\mathrm{id}}).
	\end{equation*}
	 Furthermore, one has $|\widetilde{\mathcal E}_h^m(\bm{Y}_h)-\mathcal E_h^m(\bm{Y}_h)|=O(\varepsilon^2)$ as $\varepsilon\to0$ whenever $|\bm{Y}_h-\bm{\mathrm{id}}|=O(\varepsilon)$.
	 \item[(ii).]  The approximate discrete energy $\widetilde{\mathcal E}_h^m$ is convex with respect to $\bm{Y}_h$.
	 \item[(iii).]  The approximate discrete energy $\widetilde{\mathcal E}_h^m$ is an upper bound for the interface energy $\mathcal E_h^m$, i.e. 
	\begin{equation} \label{eq:IneqEn}
		\mathcal E_h^m(\bm{Y}_h) \leq\widetilde{\mathcal E}_h^m(\bm{Y}_h), \qquad\forall\bm{Y}_h\in\underline V(\Gamma_h^m).
	\end{equation}
\end{itemize}
\end{lemma}
 
 \begin{proof}
  (i). Since $|\partial_s\bm{\mathrm{id}}|=1$, Eq.~\eqref{eq:approx-energy} directly leads to $\widetilde{\mathcal E}_h^m(\bm{\mathrm{id}})=\mathcal E_h^m(\bm{\mathrm{id}}).$ We then analyze the difference between their variations. Denote by $\bm{n}_h^m$ the piecewise constant outward unit normal on $\Gamma_h^m$. For any $\bm{\eta}\in\underline V(\Gamma_h^m)$, the first and second variations at $\bm{\mathrm{id}}$ of the energies satisfy
\begin{equation} \label{eq:energy-variations}
	\begin{aligned}
		\delta\mathcal E_h^m(\bm{\mathrm{id}};\bm{\eta})
		&=\delta\widetilde{\mathcal E}_h^m(\bm{\mathrm{id}};\bm{\eta})
		=\left(\bm{\tau}_h^m,\partial_s\bm{\eta}\right)_{\Gamma_h^m},\\
		\delta^2\mathcal E_h^m(\bm{\mathrm{id}};\bm{\eta},\bm{\eta})
		&=\|\partial_s\bm{\eta}\|_{\Gamma_h^m}^2
		-\|\bm{\tau}_h^m\cdot\partial_s\bm{\eta}\|_{\Gamma_h^m}^2=\|\bm{n}_h^m\cdot\partial_s\bm{\eta}\|_{\Gamma_h^m}^2,\\
		\delta^2\widetilde{\mathcal E}_h^m(\bm{\mathrm{id}};\bm{\eta},\bm{\eta})
		&=\|\partial_s\bm{\eta}\|_{\Gamma_h^m}^2.
	\end{aligned}
\end{equation}
The above analysis implies that $\mathcal E_h^m$ and $\widetilde{\mathcal E}_h^m$ agree with each other in value and first variation at $\bm{\mathrm{id}}$. Their second variations differ: that of $\mathcal E_h^m$ involves only the normal component of $\partial_s\bm{\eta}$, whereas that of $\widetilde{\mathcal E}_h^m$ involves the full derivative $\partial_s\bm{\eta}$. Set $\bm{\eta}=\bm{Y}_h-\bm{\mathrm{id}}$. If $|\bm{\eta}|=O(\varepsilon)$ as $\varepsilon\to0$, piecewise linearity gives
\begin{equation*}
	\|\partial_s\bm{\eta}\|_{\Gamma_h^m}^2=\sum_{j=1}^N\frac{|\bm{\eta}(\bm q_{j+1}^m)-\bm{\eta}(\bm q_j^m)|^2}{|\sigma_j^m|}\leq4\left(\sum_{j=1}^N\frac{1}{|\sigma_j^m|}\right)\max_{1\leq j\leq N}|\bm{\eta}(\bm q_j^m)|^2=O(\varepsilon^2).
\end{equation*}
Taylor expansion at $\bm{\mathrm{id}}$, together with~\eqref{eq:energy-variations} and $|\bm\tau_h^m|=1$, then gives
\begin{equation*}
	|\widetilde{\mathcal E}_h^m(\bm{Y}_h)-\mathcal E_h^m(\bm{Y}_h)|=\tfrac12\|\bm\tau_h^m\cdot\partial_s\bm{\eta}\|_{\Gamma_h^m}^2+O(\varepsilon^3)\leq\tfrac12\|\partial_s\bm{\eta}\|_{\Gamma_h^m}^2+O(\varepsilon^3)=O(\varepsilon^2).
\end{equation*}

(ii).  From Eq.~\eqref{eq:approx-energy}, the second variation of $\widetilde{\mathcal E}_h^m$ satisfies
\begin{equation*}
	\delta^2\widetilde{\mathcal E}_h^m(\bm{Y}_h;\bm{\eta},\bm{\eta})
	=\|\partial_s\bm{\eta}\|_{\Gamma_h^m}^2\geq0,
	\qquad \forall\bm{Y}_h,\bm{\eta}\in\underline V(\Gamma_h^m).
\end{equation*}
This second variation is strictly positive for every nonconstant $\bm{\eta}$. 

(iii). By Eqs.~\eqref{eq:length-energy} and \eqref{eq:approx-energy}, we have
\begin{align*}
	\mathcal E_h^m(\bm{Y}_h)
	&=\int_{\Gamma_h^m}|\partial_s\bm{Y}_h|\,\mathrm ds
	\leq\frac12\int_{\Gamma_h^m}\bigl(1+|\partial_s\bm{Y}_h|^2\bigr)\,\mathrm ds\\
	&=\frac12\mathcal E_h^m(\bm{\mathrm{id}})
	+\frac12\left(\partial_s\bm{Y}_h,\partial_s\bm{Y}_h\right)_{\Gamma_h^m}
	=\widetilde{\mathcal E}_h^m(\bm{Y}_h).
\end{align*}
\end{proof}

We now discretize the rate of change of the approximate discrete energy $\widetilde{\mathcal E}_h^m$ over the interval $(t_m,t_{m+1})$ as follows:
\begin{equation} \label{eq:approx-energy-rate}
	\begin{aligned}
		\frac{\widetilde{\mathcal E}_h^m(\bm{X}_h^{m+1})-\widetilde{\mathcal E}_h^m(\bm{\mathrm{id}})}{\Delta t_m}
		&=\frac{1}{2\Delta t_m}\left(\left(\partial_s\bm{X}_h^{m+1},\partial_s\bm{X}_h^{m+1}\right)_{\Gamma_h^m}-\left(\partial_s\bm{\mathrm{id}},\partial_s\bm{\mathrm{id}}\right)_{\Gamma_h^m}\right)\\
		&=\left(\frac{\partial_s\bm{X}_h^{m+1}+\partial_s\bm{\mathrm{id}}}{2}, \frac{\partial_s\bm{X}_h^{m+1}-\partial_s\bm{\mathrm{id}}}{\Delta t_m}\right)_{\Gamma_h^m}\\
		&=\left(\partial_s\bm{\mathrm{id}},\partial_s\bm{v}_h^m\right)_{\Gamma_h^m}+\frac{\Delta t_m}{2}\left(\partial_s\bm{v}_h^m,\partial_s\bm{v}_h^m\right)_{\Gamma_h^m}\\
		&=:	D_t\widetilde{\mathcal E}_h^m(\bm{v}_h^m),
	\end{aligned}
\end{equation}
where we define the discrete velocity $\bm{v}_h^m\in\underline V(\Gamma_h^m)$ as
\begin{equation} \label{eq:discrete-velocity}
	\bm{v}_h^m=\frac{\bm{X}_h^{m+1}-\bm{\mathrm{id}}}{\Delta t_m}.
\end{equation}

\begin{remark} 
The approximation \eqref{eq:approx-energy} for the discrete energy can be generalized to higher dimensions. For a discrete hypersurface $\Gamma_h^m\subset\mathbb R^d$, let $|\Gamma_h^m|$ denote its $(d-1)$-dimensional Hausdorff measure. We define the corresponding approximate discrete energy by
\begin{equation*}
	\widetilde{\mathcal E}_h^m(\bm{Y}_h)
	:=|\Gamma_h^m|
	-\frac12\left(\nabla_s\bm{\mathrm{id}},\nabla_s\bm{\mathrm{id}}\right)_{\Gamma_h^m}
	+\frac12\left(\nabla_s\bm{Y}_h,\nabla_s\bm{Y}_h\right)_{\Gamma_h^m}.
\end{equation*}
$\widetilde{\mathcal E}_h^m$ agrees with the surface-area energy in value and first variation at $\bm{\mathrm{id}}$. Its second variation is given by the Dirichlet quadratic form; see Eqs.~(16.118)--(16.119) in~\cite{brakke2013surface}. 
\end{remark}

\section{Derivation of the Dziuk and BGN Schemes Using the Onsager Principle}\label{sec:onsager-pfem}

In this section, we present a unified derivation of the Dziuk and BGN schemes using the Onsager principle.   Both methods correspond to the same approximation of the interface energy as given in \eqref{eq:approx-energy}, but to different dissipation functionals. We will also show that the variational derivation leads to a natural proof of the energy stability property of the two schemes.

\subsection{The Dziuk scheme}\label{sec:dziuk-scheme}

We first derive the Dziuk scheme~\cite{dziuk1990algorithm} using the Onsager principle. We need to discretize the time derivative of the energy and the dissipation functional to obtain a discrete Rayleighian functional. For the interface energy, we use the approximate discrete energy $\widetilde{\mathcal E}_h^m$ in~\eqref{eq:approx-energy} and its rate $D_t\widetilde{\mathcal E}_h^m$ given by~\eqref{eq:approx-energy-rate}. 

 We now consider the discretization of the dissipation functional. We start from the  dissipation defined in~\eqref{eq:full-dissipation} which depends on the full velocity.  Using the discrete velocity defined in~\eqref{eq:discrete-velocity}, we define the discrete dissipation as
\begin{equation} \label{eq:dziuk-dissipation}
	\Phi_{h,\mathrm D}^m(\bm{v}_h^m):=\frac12\left(\bm{v}_h^m,\bm{v}_h^m\right)_{\Gamma_h^m}.
\end{equation}
The corresponding discrete Rayleighian functional is
\begin{equation} 
	\mathcal R_{h,\mathrm D}^m(\bm{v}_h^m):=\Phi_{h,\mathrm D}^m(\bm{v}_h^m)+D_t\widetilde{\mathcal E}_h^m(\bm{v}_h^m).
\end{equation}
Notice that $\bm{v}_h^m$ is determined by the vertex displacements from $\Gamma_h^m$ to $\Gamma_h^{m+1}$. Once $\Gamma_h^m$ is known, we can  calculate the velocity by  the Onsager principle, i.e. 
\begin{equation}
	\label{eq:discreteOnsager1}
	\bm{v}_h^m=	\operatorname*{argmin}_{\bm{v}\in\underline V(\Gamma_h^m)}\ \mathcal R_{h,\mathrm D}^m(\bm{v}).
\end{equation}

Since the discrete Rayleighian functional is strictly convex and quadratic with respect to $\bm{v}$, the above optimization problem has a unique minimizer, which can be characterized by the following Euler--Lagrange equation
\begin{equation*}
	\left(\bm{v}_h^m,\bm{\eta}\right)_{\Gamma_h^m}
	+\left(\partial_s\bm{\mathrm{id}}+\Delta t_m\partial_s\bm{v}_h^m,\partial_s\bm{\eta}\right)_{\Gamma_h^m}=0,
	\qquad \forall\bm{\eta}\in\underline V(\Gamma_h^m).
\end{equation*}
Using the definition~\eqref{eq:discrete-velocity} of the discrete velocity, we obtain the fully discrete scheme introduced by Dziuk~\cite{dziuk1990algorithm}: Given an initial polygonal curve $\Gamma_h^0$ with vertices on $\Gamma(0)$,  we calculate  $\Gamma_h^{m+1}$ for $m=0,\ldots,M-1$ step by step, by first seeking $\bm{X}_h^{m+1}\in\underline V(\Gamma_h^m)$ satisfying
\begin{equation} \label{eq:dziuk}
	\left(\frac{\bm{X}_h^{m+1}-\bm{\mathrm{id}}}{\Delta t_m},\bm{\eta}\right)_{\Gamma_h^m}+\left(\partial_s\bm{X}_h^{m+1},\partial_s\bm{\eta}\right)_{\Gamma_h^m}=0, \qquad \forall\bm{\eta}\in\underline V(\Gamma_h^m),
\end{equation}
and then  updating the curve by  $\Gamma_h^{m+1}=\bm{X}_h^{m+1}(\Gamma_h^m)$.

The energy stability of the Dziuk scheme is known in the literature~\cite{barrett2020parametric}. Here we give an alternative and more natural proof, which is based on the above Onsager variational framework.

\begin{proposition}[Energy stability]\label{prop:Dziuk-stability}
Let $\{\bm{X}_h^{m+1}\}_{m=0}^{M-1}$ be a solution sequence of Eq.~\eqref{eq:dziuk}. Then we have
\begin{equation} \label{eq:dziuk-stability}
	|\Gamma_h^{m+1}|+\Delta t_m\|\bm{v}_h^m\|_{\Gamma_h^m}^2
	\leq|\Gamma_h^m|, \qquad m=0,\ldots,M-1.
\end{equation}
Moreover, the approximate discrete energy $\widetilde{\mathcal E}_h^m(\bm{X}_h^{m+1})$ is nonincreasing in $m$.
\end{proposition}

\begin{proof}
Taking $\bm{\eta}=\bm{X}_h^{m+1}-\bm{\mathrm{id}}=\Delta t_m\bm{v}_h^m$ in Eq.~\eqref{eq:dziuk} gives
\begin{equation} \label{eq:dziuk-test-refined}
	\Delta t_m\|\bm{v}_h^m\|_{\Gamma_h^m}^2+\left(\partial_s\bm{X}_h^{m+1},\partial_s(\bm{X}_h^{m+1}-\bm{\mathrm{id}})\right)_{\Gamma_h^m}=0.
\end{equation}
By the definition~\eqref{eq:approx-energy} of the approximate discrete energy, we obtain
\begin{equation} \label{eq:dziuk-energy-refined}
	\begin{aligned}
		&\widetilde{\mathcal E}_h^m(\bm{X}_h^{m+1})-\widetilde{\mathcal E}_h^m(\bm{\mathrm{id}})\\
		&= \frac12\left(\partial_s\bm{X}_h^{m+1}, \partial_s\bm{X}_h^{m+1}\right)_{\Gamma_h^m}-\frac12\left(\partial_s\bm{\mathrm{id}}, \partial_s\bm{\mathrm{id}}\right)_{\Gamma_h^m}\\
		&=\frac12\left(\partial_s\bm{X}_h^{m+1}+\partial_s\bm{\mathrm{id}}, \partial_s\left(\bm{X}_h^{m+1}-\bm{\mathrm{id}}\right)\right)_{\Gamma_h^m}\\
		&=\left(\partial_s\bm{X}_h^{m+1},\partial_s(\bm{X}_h^{m+1}-\bm{\mathrm{id}})\right)_{\Gamma_h^m}-\frac12\left\|\partial_s(\bm{X}_h^{m+1}-\bm{\mathrm{id}})\right\|_{\Gamma_h^m}^2\\
		&=-\Delta t_m\|\bm{v}_h^m\|_{\Gamma_h^m}^2-\frac12\left\|\partial_s(\bm{X}_h^{m+1}-\bm{\mathrm{id}})\right\|_{\Gamma_h^m}^2\leq0.
\end{aligned}
\end{equation}
Here we have used Eq.~\eqref{eq:dziuk-test-refined} in the last equality. Using Lemma~\ref{lem:energy-bound}~(iii) and the fact that $\mathcal E_h^m(\bm{X}_h^{m+1})=|\Gamma_h^{m+1}|$ and $\widetilde{\mathcal E}_h^m(\bm{\mathrm{id}})=|\Gamma_h^m|$, we have 
\begin{equation*}
	\widetilde{\mathcal E}_h^m(\bm{X}_h^{m+1})-\widetilde{\mathcal E}_h^m(\bm{\mathrm{id}})\geq 	{\mathcal E}_h^m(\bm{X}_h^{m+1})-\widetilde{\mathcal E}_h^m(\bm{\mathrm{id}})=|\Gamma_h^{m+1}|	-	|\Gamma_h^{m}|.
\end{equation*}
By combining this equation with Eq.~\eqref{eq:dziuk-energy-refined}, we  prove Eq.~\eqref{eq:dziuk-stability}. Furthermore, we also have the following comparison of the approximate discrete energy $\widetilde{\mathcal E}_h^m$ between two consecutive time steps:
\begin{equation*}
	\widetilde{\mathcal E}_h^{m+1}(\bm{X}_h^{m+2})\leq\widetilde{\mathcal E}_h^{m+1}(\bm{\mathrm{id}})=|\Gamma_h^{m+1}|=\mathcal E_h^m(\bm{X}_h^{m+1})\leq\widetilde{\mathcal E}_h^m(\bm{X}_h^{m+1}).
\end{equation*}
Here we use again Eq.~\eqref{eq:dziuk-energy-refined} for $m+1$. Hence, the approximate discrete energy is nonincreasing in $m$.
\end{proof}

\subsection{The BGN scheme}

We now derive the  BGN scheme~\cite{Barrett2007OnTV} using the Onsager principle. For the energy functional, we still use the approximate discrete energy $\widetilde{\mathcal E}_h^m$ defined by~\eqref{eq:approx-energy} and the discrete rate of change $D_t\widetilde{\mathcal E}_h^m$ given by~\eqref{eq:approx-energy-rate}.

 Here, we discretize the normal-velocity dependent dissipation functional~\eqref{eq:normal-dissipation} instead of the full-velocity dependent dissipation functional~\eqref{eq:full-dissipation} used in Section~\ref{sec:dziuk-scheme}. Furthermore, we do not use the discrete normal velocity $\bm{v}_h^m\cdot\bm{n}_h^m$ directly. Instead, we consider its $L^2$-projection $-\kappa_h^{m+1}\in V(\Gamma_h^m)$  in the following sense:
\begin{equation*}
	\left(\bm{v}_h^m,\chi\bm{n}_h^m\right)_{\Gamma_h^m}^h+\left(\kappa_h^{m+1},\chi\right)_{\Gamma_h^m}^h=0, \qquad \forall\chi\in V(\Gamma_h^m).
\end{equation*}
Here, we use the discrete mass-lumped inner product. Using the projected normal velocity $-\kappa_h^{m+1}$ in the discretization of the dissipation~\eqref{eq:normal-dissipation}, we obtain
\begin{equation} \label{eq:bgn-dissipation}
	\Phi_{h,\mathrm B}^m(\kappa_h^{m+1}) :=\frac12\left(\kappa_h^{m+1},\kappa_h^{m+1}\right)_{\Gamma_h^m}^h.
\end{equation}
The corresponding Rayleighian is
\begin{equation*}
	\mathcal R_{h,\mathrm B}^m(\bm{v}_h^m, \kappa_h^{m+1})
	:=\Phi_{h,\mathrm B}^m(\kappa_h^{m+1})+D_t\widetilde{\mathcal E}_h^m(\bm{v}_h^m).
\end{equation*}

Given $\Gamma_h^m$, we determine $(\bm{v}_h^m,\kappa_h^{m+1})$ by the Onsager principle, i.e. 
\begin{equation}
\label{e:discreteOnsager2}
\begin{aligned}
	&(\bm{v}_h^m,\kappa_h^{m+1})=
	\operatorname*{argmin}_{\substack{\bm{v}_h\in\underline V(\Gamma_h^m)\\\kappa_h\in V(\Gamma_h^m)}}
	\mathcal R_{h,\mathrm B}^m(\bm{v}_h,\kappa_h)\\
	&\text{s.t.}\quad
	\left(\bm{v}_h,\chi\bm{n}_h^m\right)_{\Gamma_h^m}^h
	+\left(\kappa_h,\chi\right)_{\Gamma_h^m}^h=0,
	\qquad\forall\chi\in V(\Gamma_h^m).
\end{aligned}
\end{equation}
Once $\bm{v}_h^m$ has been determined, we recover $\bm{X}_h^{m+1}$ from~\eqref{eq:discrete-velocity} and obtain the updated curve $\Gamma_h^{m+1}$.

Once again $\mathcal R_{h,\mathrm B}^m(\bm{v}_h, \kappa_h)$ is quadratic with respect to $(\bm v_h,\kappa_h)$. By introducing a Lagrange multiplier $\lambda_h\in V(\Gamma_h^m)$, we define a Lagrangian functional by
\begin{equation} 
	\mathcal L_{h,\mathrm B}^m(\bm{v}_h,\kappa_h,\lambda_h)
	:=\mathcal R_{h,\mathrm B}^m(\bm{v}_h, \kappa_h)+\left(\bm{v}_h,\lambda_h\bm{n}_h^m\right)_{\Gamma_h^m}^h+\left(\kappa_h,\lambda_h\right)_{\Gamma_h^m}^h.
\end{equation}
The  Euler--Lagrange equations corresponding to \eqref{e:discreteOnsager2} are
\begin{subnumcases}{}
	\left(\partial_s\bm{X}_h^{m+1},\partial_s\bm{\eta}\right)_{\Gamma_h^m}+\left(\lambda_h\bm{n}_h^m,\bm{\eta}\right)_{\Gamma_h^m}^h=0,
	& $\forall\bm{\eta}\in\underline V(\Gamma_h^m)$, \label{eq:bgn-el-velocity}\\
	\left(\kappa_h^{m+1}+\lambda_h,\zeta\right)_{\Gamma_h^m}^h=0,
	& $\forall\zeta\in V(\Gamma_h^m)$,	\label{eq:bgn-el-curvature}\\
	\left(\bm{v}_h^m,\chi\bm{n}_h^m\right)_{\Gamma_h^m}^h+\left(\kappa_h^{m+1},\chi\right)_{\Gamma_h^m}^h=0,
	& $\forall\chi\in V(\Gamma_h^m)$. \label{eq:bgn-el-multiplier}
\end{subnumcases}
Notice that \eqref{eq:bgn-el-curvature} implies $\lambda_h=-\kappa_h^{m+1}$. By substituting the relation into Eq.~\eqref{eq:bgn-el-velocity} and using Eq.~\eqref{eq:discrete-velocity} in~\eqref{eq:bgn-el-multiplier}, we obtain the fully discrete BGN scheme: Given an initial polygonal curve $\Gamma_h^0$ with vertices on $\Gamma(0)$, we seek $\Gamma_h^{m+1}$ step by step for  $m=0,\ldots,M-1$, by first seeking $(\bm{X}_h^{m+1},\kappa_h^{m+1})\in\underline V(\Gamma_h^m)\times V(\Gamma_h^m)$ satisfying
\begin{subequations} \label{eq:bgn}
	\begin{align}
		\left(\kappa_h^{m+1}\bm{n}_h^m,\bm{\eta}\right)_{\Gamma_h^m}^h-\left(\partial_s\bm{X}_h^{m+1},\partial_s\bm{\eta}\right)_{\Gamma_h^m}&=0,
		&&\forall\bm{\eta}\in\underline V(\Gamma_h^m), \label{eq:bgn-curvature}\\
		\left(\frac{\bm{X}_h^{m+1}-\bm{\mathrm{id}}}{\Delta t_m}, \chi\bm{n}_h^m\right)_{\Gamma_h^m}^h+\left(\kappa_h^{m+1},\chi\right)_{\Gamma_h^m}^h&=0,
		&&\forall\chi\in V(\Gamma_h^m), \label{eq:bgn-velocity}
	\end{align}
\end{subequations}
and then updating the curve by $\Gamma_h^{m+1}=\bm{X}_h^{m+1}(\Gamma_h^m)$. Notice that \eqref{eq:bgn-curvature} can be seen as an approximation of the following geometric identity:
\begin{equation*}
	\kappa\bm{n}=-\partial_{ss}\x.
\end{equation*}
The equation is directly used  in the original derivation of the BGN scheme~\cite{Barrett2007OnTV}.

As with the Dziuk scheme, the unconditional energy stability of the fully discrete BGN scheme is known in the literature~\cite[Theorem~77]{barrett2020parametric}. We present a simple proof of the property based on the variational framework.

\begin{proposition}[Energy stability]\label{prop:BGN-Stability}
Let $\{(\bm{X}_h^{m+1},\kappa_h^{m+1})\}_{m=0}^{M-1}$ be a solution sequence of Eq.~\eqref{eq:bgn}. Then we have
\begin{equation} \label{eq:bgn-stability}
	|\Gamma_h^{m+1}|+\Delta t_m\left(\|\kappa_h^{m+1}\|_{\Gamma_h^m}^h\right)^2
	\leq|\Gamma_h^m|, \qquad m=0,\ldots,M-1.
\end{equation}
Moreover, the approximate discrete energy $\widetilde{\mathcal E}_h^m(\bm{X}_h^{m+1})$ is nonincreasing in $m$.
\end{proposition}

\begin{proof} The proof is similar to that of Proposition~\ref{prop:Dziuk-stability}. Taking $\chi=\kappa_h^{m+1}$ in Eq.~\eqref{eq:bgn-velocity} and $\bm{\eta}=\bm{X}_h^{m+1}-\bm{\mathrm{id}}=\Delta t_m\bm{v}_h^m$ in Eq.~\eqref{eq:bgn-curvature} yields
\begin{equation} \label{eq:bgn-test-refined}
	\Delta t_m\left(\|\kappa_h^{m+1}\|_{\Gamma_h^m}^h\right)^2
	+\left(\partial_s\bm{X}_h^{m+1},\partial_s(\bm{X}_h^{m+1}-\bm{\mathrm{id}})\right)_{\Gamma_h^m}=0.
\end{equation}
Using Eqs.~\eqref{eq:approx-energy} and \eqref{eq:bgn-test-refined}, we obtain
\begin{equation} \label{eq:bgn-energy-refined}
	\begin{aligned}
		&\widetilde{\mathcal E}_h^m(\bm{X}_h^{m+1})-\widetilde{\mathcal E}_h^m(\bm{\mathrm{id}})\\
		&=\left(\partial_s\bm{X}_h^{m+1},\partial_s(\bm{X}_h^{m+1}-\bm{\mathrm{id}})\right)_{\Gamma_h^m}
		-\frac12\left\|\partial_s(\bm{X}_h^{m+1}-\bm{\mathrm{id}})\right\|_{\Gamma_h^m}^2\\
		&=-\Delta t_m\left(\|\kappa_h^{m+1}\|_{\Gamma_h^m}^h\right)^2
		-\frac12\left\|\partial_s(\bm{X}_h^{m+1}-\bm{\mathrm{id}})\right\|_{\Gamma_h^m}^2\leq0.
	\end{aligned}
\end{equation}
\setlength{\emergencystretch}{3em}
Since $\mathcal E_h^m(\bm{X}_h^{m+1})=|\Gamma_h^{m+1}|$ and $\widetilde{\mathcal E}_h^m(\bm{\mathrm{id}})=|\Gamma_h^m|$, combining Eq.~\eqref{eq:bgn-energy-refined} with Lemma~\ref{lem:energy-bound}~(iii) proves Eq.~\eqref{eq:bgn-stability}. The nonincreasing property of $\widetilde{\mathcal E}_h^m(\bm{X}_h^{m+1})$ follows by comparing two consecutive time steps.
\end{proof}

\section{The Curvature-Adaptive Scheme}

We now use the Onsager principle to construct a new linear fully discrete scheme for mean curvature flow. We  establish well-posedness and unconditional energy stability of the scheme. In the next section, we will show that the scheme has a curvature-adaptive property that naturally concentrates vertices in regions of large curvature magnitude.

\subsection{Derivation of the scheme}

We still use the approximate discrete energy $\widetilde{\mathcal E}_h^m$ defined by~\eqref{eq:approx-energy} and its rate $D_t\widetilde{\mathcal E}_h^m$ given by~\eqref{eq:approx-energy-rate}. Starting from the normal-velocity dissipation~\eqref{eq:normal-dissipation}, we define the discrete dissipation as follows:
\begin{equation} 
	\Phi_h^m(\bm{v}_h^m):=\frac12\left(\bm{v}_h^m\cdot\bm{n}_h^m,\bm{v}_h^m\cdot\bm{n}_h^m\right)_{\Gamma_h^m}^h.
\end{equation}
Here we use the mass-lumped inner product as in the BGN scheme. However, we directly use the discrete normal velocity instead of its projection onto $V(\Gamma_h^m)$. The corresponding Rayleighian is defined as
\begin{equation} 
	\mathcal R_h^m(\bm{v}_h^m):=\Phi_h^m(\bm{v}_h^m)+D_t\widetilde{\mathcal E}_h^m(\bm{v}_h^m).
\end{equation}

As in the derivation of the Dziuk and BGN schemes, we use the Onsager principle to calculate $\bm{v}_h^m$ as follows:
\begin{equation}\label{eq:discOnsager3}
	\bm{v}_h^m=	\operatorname*{argmin}_{\bm{v}_h\in\underline V(\Gamma_h^m)}\ \mathcal R_h^m(\bm{v}_h).
\end{equation}
The corresponding Euler--Lagrange equation is
\begin{equation*}
	\left((\bm{n}_h^m\otimes\bm{n}_h^m)\bm{v}_h^m,\bm{\eta}\right)_{\Gamma_h^m}^h
	+\left(\partial_s\bm{\mathrm{id}}+\Delta t_m\partial_s\bm{v}_h^m,\partial_s\bm{\eta}\right)_{\Gamma_h^m}=0,
	\qquad \forall\bm{\eta}\in\underline V(\Gamma_h^m).
\end{equation*}
Here $\otimes$ denotes the outer product: $\bm{a}\otimes\bm{b}=\bm{a}\bm{b}^{\top}$. Using Eq.~\eqref{eq:discrete-velocity}, we obtain the fully discrete scheme: Given an initial polygonal curve $\Gamma_h^0$ with vertices on the smooth initial curve $\Gamma(0)$, we seek $\Gamma_h^{m+1}$ step by step for $m=0,\ldots,M-1$, by first calculating $\bm{X}_h^{m+1}\in\underline V(\Gamma_h^m)$ satisfying
\begin{equation} \label{eq:fully-discrete}
	\left((\bm{n}_h^m\otimes\bm{n}_h^m)\frac{\bm{X}_h^{m+1}-\bm{\mathrm{id}}}{\Delta t_m},\bm{\eta}\right)_{\Gamma_h^m}^h
	+\left(\partial_s\bm{X}_h^{m+1},\partial_s\bm{\eta}\right)_{\Gamma_h^m}=0,
	\qquad \forall\bm{\eta}\in\underline V(\Gamma_h^m),
\end{equation}
and then updating the curve by $\Gamma_h^{m+1}=\bm{X}_h^{m+1}(\Gamma_h^m)$. We refer to~\eqref{eq:fully-discrete} as the curvature-adaptive scheme, which is linear and semi-implicit, with geometric quantities evaluated on $\Gamma_h^m$. \footnote{After completing the work and preparing the paper, we found that a recent paper mentions the scheme as an equivalent form of the BGN scheme without providing detailed analysis \cite{GaoLiTang2026Dual}. }

\subsection{Existence, uniqueness, and energy stability}

We first establish existence and uniqueness of the solution to Eq.~\eqref{eq:fully-discrete}. The proof uses the following  property of the unit normals, which is satisfied for simple closed polygonal curves.

\hypertarget{ass:normal-span}{\textsc{Assumption (A).}} \textit{Let $\Gamma_h^m$ be a polygonal curve with unit edge normals $\bm{n}_j^m=\bm{n}_h^m|_{\sigma_j^m}$. We always assume that}
\begin{equation} \label{eq:normal-span}
	\operatorname{span}\left\{\bm{n}_j^m:j=1,\ldots,N\right\}=\mathbb R^2.
\end{equation}

\begin{theorem}[Existence and uniqueness]
If $\Gamma_h^m$ satisfies Assumption~\hyperlink{ass:normal-span}{(A)}, then Eq.~\eqref{eq:fully-discrete} admits a unique solution $\bm{X}_h^{m+1}$ in $\underline V(\Gamma_h^m)$.
\end{theorem}

\begin{proof}
Since Eq.~\eqref{eq:fully-discrete} is a finite-dimensional linear system with the same number of equations as unknowns, existence follows from uniqueness. We therefore consider the corresponding homogeneous system: find $\bm{X}\in\underline V(\Gamma_h^m)$ such that
\begin{equation*}
	\left((\bm{n}_h^m\otimes\bm{n}_h^m)\bm{X},\bm{\eta}\right)_{\Gamma_h^m}^h
	+\Delta t_m\left(\partial_s\bm{X},\partial_s\bm{\eta}\right)_{\Gamma_h^m}=0,
	\qquad \forall\bm{\eta}\in\underline V(\Gamma_h^m).
\end{equation*}
Taking $\bm{\eta}=\bm{X}$ gives
\begin{equation*}
	\left(\left\|\bm{X}\cdot\bm{n}_h^m\right\|_{\Gamma_h^m}^h\right)^2
	+\Delta t_m\left\|\partial_s\bm{X}\right\|_{\Gamma_h^m}^2=0.
\end{equation*}
Since $\Delta t_m>0$, both nonnegative terms vanish. In particular, $\partial_s\bm{X}=\bm{0}$. The connectivity of $\Gamma_h^m$ then implies that $\bm{X}$ is a constant vector $\bm{X}^{\,c}\in\mathbb R^2$. By the definition~\eqref{eq:lumped-product},
\begin{equation*}
	0=\left(\left\|\bm{X}^{\,c}\cdot\bm{n}_h^m\right\|_{\Gamma_h^m}^h\right)^2
	=\sum_{j=1}^{N}|\sigma_j^m|\left|\bm{X}^{\,c}\cdot\bm{n}_j^m\right|^2.
\end{equation*}
Since $|\sigma_j^m|>0$, we have $\bm{X}^{\,c}\cdot\bm{n}_j^m=0$ for every $j$. The  condition~\eqref{eq:normal-span} implies that $\bm{X}^{\,c}=\bm{0}$. Hence, the homogeneous system has only the zero solution, which implies the uniqueness of the solution of Eq.~\eqref{eq:fully-discrete}.
\end{proof}

We next examine the energy stability of the fully discrete curvature-adaptive scheme~\eqref{eq:fully-discrete}.

\begin{theorem}[Unconditional energy stability]
\label{thm:energy-stability}
Let $\{\bm{X}_h^{m+1}\}_{m=0}^{M-1}$ be a solution sequence of Eq.~\eqref{eq:fully-discrete}, and set $v_{n,h}^m=\bm{v}_h^m\cdot\bm{n}_h^m$. Then we have
\begin{equation} \label{eq:length-stability}
	|\Gamma_h^{m+1}|
	+\Delta t_m\left(\left\|v_{n,h}^m\right\|_{\Gamma_h^m}^h\right)^2
	\leq|\Gamma_h^m|.
\end{equation}
Moreover, the approximate discrete energy $\widetilde{\mathcal E}_h^m(\bm{X}_h^{m+1})$ is nonincreasing in $m$.
\end{theorem}

\begin{proof} The proof is similar to that for the Dziuk scheme and the BGN scheme in Section~\ref{sec:onsager-pfem}. Taking $\bm{\eta}=\bm{X}_h^{m+1}-\bm{\mathrm{id}}=\Delta t_m\bm{v}_h^m$ in Eq.~\eqref{eq:fully-discrete} gives
\begin{equation*}
	\Delta t_m\left(\left\|v_{n,h}^m\right\|_{\Gamma_h^m}^h\right)^2
	+\left(\partial_s\bm{X}_h^{m+1},\partial_s(\bm{X}_h^{m+1}-\bm{\mathrm{id}})\right)_{\Gamma_h^m}=0.
\end{equation*}
Using the definition~\eqref{eq:approx-energy} of the approximate discrete energy, we then obtain
\begin{equation} \label{eq:adaptive-energy}
	\begin{aligned}
		&\widetilde{\mathcal E}_h^m(\bm{X}_h^{m+1})-\widetilde{\mathcal E}_h^m(\bm{\mathrm{id}})\\
		&=\left(\partial_s\bm{X}_h^{m+1},\partial_s(\bm{X}_h^{m+1}-\bm{\mathrm{id}})\right)_{\Gamma_h^m}
		-\frac12\left\|\partial_s(\bm{X}_h^{m+1}-\bm{\mathrm{id}})\right\|_{\Gamma_h^m}^2\\
		&=-\Delta t_m\left(\left\|v_{n,h}^m\right\|_{\Gamma_h^m}^h\right)^2
		-\frac12\left\|\partial_s(\bm{X}_h^{m+1}-\bm{\mathrm{id}})\right\|_{\Gamma_h^m}^2\leq0.
	\end{aligned}
\end{equation}
\setlength{\emergencystretch}{3em}
Since $\mathcal E_h^m(\bm{X}_h^{m+1})=|\Gamma_h^{m+1}|$ and $\widetilde{\mathcal E}_h^m(\bm{\mathrm{id}})=|\Gamma_h^m|$, combining Eq.~\eqref{eq:adaptive-energy} and Lemma~\ref{lem:energy-bound}~(iii) proves Eq.~\eqref{eq:length-stability}. This further leads to the following comparison between two consecutive time steps:
\begin{equation*}
	\widetilde{\mathcal E}_h^{m+1}(\bm{X}_h^{m+2})\leq\widetilde{\mathcal E}_h^{m+1}(\bm{\mathrm{id}})=|\Gamma_h^{m+1}|=\mathcal E_h^m(\bm{X}_h^{m+1})\leq\widetilde{\mathcal E}_h^m(\bm{X}_h^{m+1}).
\end{equation*}
Hence, the approximate discrete energy is nonincreasing with respect to $m$.
\end{proof}

\section{Analysis of the Curvature Adaptivity}
\label{sec:adaptivity}

In this section, we will show that the scheme~\eqref{eq:fully-discrete} has an important curvature-adaptive property: the vertices naturally concentrate in regions of large curvature magnitude. To better explain the adaptivity of the scheme, we consider the associated semidiscrete scheme. 

\subsection{Semidiscrete scheme}

The semidiscrete scheme associated with~\eqref{eq:fully-discrete} can be given as follows. Given an initial polygonal curve $\Gamma_h(0)$ with vertices on $\Gamma(0)$, we seek an evolving polygonal curve $\Gamma_h(t)$ with velocity $\bm{v}_h(\cdot,t)\in\underline V(\Gamma_h(t))$ such that, for all $t\in(0,T]$,
\begin{equation} \label{eq:semidiscrete}
	\left((\bm{n}_h\otimes\bm{n}_h)\bm{v}_h,\bm{\eta}\right)_{\Gamma_h(t)}^h
	+\left(\partial_s\bm{\mathrm{id}},\partial_s\bm{\eta}\right)_{\Gamma_h(t)}=0,
	\qquad \forall\bm{\eta}\in\underline V(\Gamma_h(t)).
\end{equation}
Throughout this section, we assume that $\Gamma_h(t)$ remains a simple closed polygon with positive edge lengths for $t\in[0,T]$. Here $\bm{n}_h$ is the piecewise constant outward unit normal to $\Gamma_h(t)$. 

For the analysis below, we introduce more notation. Let $\{\bm{q}_j(t)\}_{j=1}^{N}$ denote the vertices of $\Gamma_h(t)$ ordered counterclockwise. We assume $\bm{q}_j(t)$ is differentiable in time for all $j$. On each edge $\sigma_j(t)=\overline{\bm{q}_j(t)\bm{q}_{j+1}(t)}$, let $\bm{h}_j(t)=\bm{q}_{j+1}(t)-\bm{q}_j(t)$. Then the unit  tangent and  unit outward normal are given by
\begin{equation} \label{eq:edge-frame}
	\bm{\tau}_j(t)=\left.\partial_s\bm{\mathrm{id}}\right|_{\sigma_j(t)}
	=\frac{\bm{h}_j(t)}{|\bm{h}_j(t)|},
	\qquad \bm{n}_j(t)=\left.\bm{n}_h(\cdot,t)\right|_{\sigma_j(t)}.
\end{equation}
Here $|\bm{h}_j(t)|=|\sigma_j(t)|$, and $\bm{n}_j(t)$ is the clockwise rotation of $\bm{\tau}_j(t)$ by $\pi/2$. The nodal velocities are given by
\begin{equation*}
	\bm{v}_j(t)=\frac{\mathrm d\bm{q}_j(t)}{\mathrm dt}
	=\bm{v}_h\bigl(\bm{q}_j(t),t\bigr),
	\qquad j=1,\ldots,N.
\end{equation*}
On each edge, $\partial_s\bm{v}_h|_{\sigma_j}=(\bm{v}_{j+1}-\bm{v}_j)/|\bm{h}_j|$. Differentiating the edge lengths and taking $\bm{\eta}=\bm{v}_h$ in Eq.~\eqref{eq:semidiscrete} yield the length dissipation law for the semidiscrete scheme:
\begin{equation*}
	\begin{aligned}
		\frac{\mathrm d}{\mathrm dt}|\Gamma_h(t)|
		&=\frac{\mathrm d}{\mathrm dt}\sum_{j=1}^N|\bm{h}_j(t)|
		=\sum_{j=1}^N\bm{\tau}_j\cdot(\bm{v}_{j+1}-\bm{v}_j)\\
		&=\left(\partial_s\bm{\mathrm{id}},\partial_s\bm{v}_h\right)_{\Gamma_h(t)}
		=-\left(\left\|\bm{v}_h\cdot\bm{n}_h\right\|_{\Gamma_h(t)}^h\right)^2\leq0.
	\end{aligned}
\end{equation*}

\subsection{Nodal velocities}

We now characterize the nodal velocities of the semidiscrete scheme~\eqref{eq:semidiscrete}. We denote by $\{\bm{e}_1,\bm{e}_2\}$ the standard basis of $\mathbb R^2$. Using the definition~\eqref{eq:lumped-product} of the mass-lumped inner product, we test Eq.~\eqref{eq:semidiscrete} with $\bm{\eta}=\phi_j^{\Gamma_h(t)}\bm{e}_k$, $k=1,2$, to obtain the nodal vector equation
\begin{equation} \label{eq:nodal-equation}
	\frac12\left(|\bm{h}_{j-1}|(\bm{n}_{j-1}\otimes\bm{n}_{j-1})
	+|\bm{h}_j|(\bm{n}_j\otimes\bm{n}_j)\right)\bm{v}_j 
	=\bm{\tau}_j-\bm{\tau}_{j-1}, \qquad j=1,\ldots,N.
\end{equation}

\begin{figure}[htbp]
	\centering
	\includegraphics[width=0.35\textwidth]{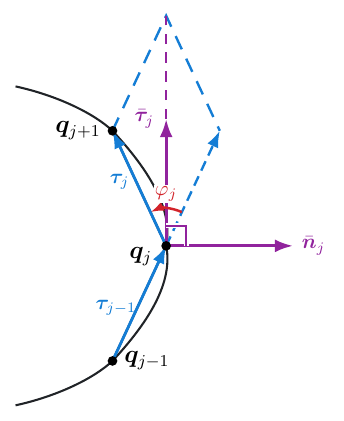}
	\caption{Local angle-bisector basis $\{\bar{\bm{\tau}}_j,\bar{\bm{n}}_j\}$ and signed turning angle $\varphi_j$.}
	\label{fig:local-basis}
\end{figure}

To describe the nodal motion relative to both adjacent edges, we introduce a local angle-bisector basis at vertex $\bm{q}_j$ as shown in Fig.~\ref{fig:local-basis}. For the simple closed polygons considered here, $\bm{\tau}_{j-1}+\bm{\tau}_j\neq\bm{0}$. We define the angle-bisector unit tangent by
\begin{equation*}
	\bar{\bm{\tau}}_j := \frac{\bm{\tau}_{j-1}+\bm{\tau}_j}{|\bm{\tau}_{j-1}+\bm{\tau}_j|}.
\end{equation*}
Let the corresponding unit normal $\bar{\bm{n}}_j$ be the clockwise rotation of $\bar{\bm{\tau}}_j$ by $\pi/2$. We easily have 
\begin{equation*}
	\bar{\bm{n}}_j = \frac{\bm{n}_{j-1}+\bm{n}_j}{|\bm{n}_{j-1}+\bm{n}_j|}.
\end{equation*}
We thus obtain a local orthonormal basis $\{\bar{\bm{\tau}}_j,\bar{\bm{n}}_j\}$. Let
\begin{equation*}
	\varphi_j:=\operatorname{angle}(\bm{\tau}_{j-1}\rightarrow \bm{\tau}_j)\in(-\pi,\pi)
\end{equation*}
be the signed turning angle from $\bm{\tau}_{j-1}$ to $\bm{\tau}_{j}$, taking positive sign for counterclockwise turning. Equivalently, if $\theta_j$ denotes the direction angle of the unit tangent $\bm{\tau}_j$, measured counterclockwise from the positive $x$-axis, then $\varphi_j$ is obtained by reducing $\theta_j-\theta_{j-1}$ to $(-\pi,\pi)$ modulo $2\pi$.

For brevity in notation, we set
\begin{equation*}
	s_j=\sin\frac{\varphi_j}{2}, \qquad c_j=\cos\frac{\varphi_j}{2}>0.
\end{equation*}
In the basis $\{\bar{\bm{\tau}}_j,\bar{\bm{n}}_j\}$, the adjacent tangents and normals satisfy
\begin{equation} \label{eq:edge-decomposition}
	\begin{aligned}
		&\bm{\tau}_{j-1}=c_j\,\bar{\bm{\tau}}_j+s_j\,\bar{\bm{n}}_j,\qquad
		\bm{\tau}_j=c_j\,\bar{\bm{\tau}}_j-s_j\,\bar{\bm{n}}_j,\\
		&\bm{n}_{j-1}=-s_j\,\bar{\bm{\tau}}_j+c_j\,\bar{\bm{n}}_j,\qquad
		\bm{n}_j=s_j\,\bar{\bm{\tau}}_j+c_j\,\bar{\bm{n}}_j.
	\end{aligned}
\end{equation}
We decompose the nodal velocity as
\begin{equation} \label{eq:velocity-decomposition}
	\bm{v}_j = u_j\,\bar{\bm{\tau}}_j + w_j\,\bar{\bm{n}}_j,
\end{equation}
where $u_j=\bm{v}_j\cdot\bar{\bm{\tau}}_j$ and $w_j=\bm{v}_j\cdot\bar{\bm{n}}_j$ are the components of the nodal velocity in the local angle-bisector basis at $\bm{q}_j$. The following theorem characterizes both components.
\begin{theorem}[Nodal velocities]
\label{thm:nodal-velocity}
Let $\bm{v}_j$ satisfy Eq.~\eqref{eq:nodal-equation}, with $u_j$ and $w_j$ as in Eq.~\eqref{eq:velocity-decomposition}. Then the following two facts hold:
\begin{enumerate}
\item[(i)] If the turning angle $\varphi_j=0$, then the tangential component $u_j$ is undetermined and the normal component $w_j=0$.
\item[(ii)] If the turning angle  $\varphi_j\neq0$, the two  components of velocity are uniquely determined by
\begin{subequations}
\label{eq:velocity-components}
\begin{align}
	u_j&=\bm{v}_j\cdot\bar{\bm{\tau}}_j =\frac{|\bm{h}_j|-|\bm{h}_{j-1}|}{|\bm{h}_{j-1}||\bm{h}_j|\cos\frac{\varphi_j}{2}},
	\label{eq:tangential-velocity}\\
	w_j&=\bm{v}_j\cdot\bar{\bm{n}}_j =-\frac{(|\bm{h}_j|+|\bm{h}_{j-1}|)\sin\frac{\varphi_j}{2}}{|\bm{h}_{j-1}||\bm{h}_j|\cos^2\frac{\varphi_j}{2}}.
	\label{eq:normal-velocity}
\end{align}
\end{subequations}
\end{enumerate}
\end{theorem}

\begin{proof}
Using $(\bm{a}\otimes\bm{a})\bm{b}=(\bm{a}\cdot\bm{b})\bm{a}$, we rewrite Eq.~\eqref{eq:nodal-equation} as
\begin{equation*}
    |\bm{h}_{j-1}|(\bm{v}_j\cdot\bm{n}_{j-1})\bm{n}_{j-1}
    +|\bm{h}_j|(\bm{v}_j\cdot\bm{n}_j)\bm{n}_j
    =2(\bm{\tau}_j-\bm{\tau}_{j-1}).
\end{equation*}
We substitute Eqs.~\eqref{eq:edge-decomposition} and \eqref{eq:velocity-decomposition} into the equation and take inner products with $\bar{\bm{\tau}}_j$ and $\bar{\bm{n}}_j$ to obtain
\begin{equation*}
	\begin{pmatrix}
		s_j^2\bigl(|\bm{h}_{j-1}|+|\bm{h}_j|\bigr)
		& s_jc_j\bigl(|\bm{h}_j|-|\bm{h}_{j-1}|\bigr)\\
		s_jc_j\bigl(|\bm{h}_j|-|\bm{h}_{j-1}|\bigr)
		& c_j^2\bigl(|\bm{h}_{j-1}|+|\bm{h}_j|\bigr)
	\end{pmatrix}
	\begin{pmatrix}u_j\\w_j\end{pmatrix}
	=\begin{pmatrix}0\\-4s_j\end{pmatrix}.
\end{equation*}
The coefficient matrix has determinant $4|\bm{h}_{j-1}|\,|\bm{h}_j|\,s_j^2c_j^2$. Since the edge lengths are positive and $c_j>0$, it is invertible if and only if $\varphi_j\neq0$. In this case solving the system leads to Eq.~\eqref{eq:velocity-components}. If $\varphi_j=0$, then $s_j=0$ and $c_j=1$, so the system gives $w_j=0$ and imposes no condition on the tangential component $u_j$.
\end{proof}

For $\varphi_j\ne0$, the velocity formulas~\eqref{eq:velocity-components} have a direct geometric interpretation. Eq.~\eqref{eq:normal-velocity} gives $w_j<0$ at a convex vertex ($\varphi_j>0$) and $w_j>0$ at a concave vertex ($\varphi_j<0$), corresponding to inward and outward normal motion, respectively, consistent with mean curvature flow. Eq.~\eqref{eq:tangential-velocity} shows that the tangential motion is along $\bar{\bm{\tau}}_j$ when $|\bm{h}_j|>|\bm{h}_{j-1}|$, in the opposite direction when $|\bm{h}_j|<|\bm{h}_{j-1}|$, and vanishes when $|\bm{h}_j|=|\bm{h}_{j-1}|$. Moreover, when the two edge lengths are fixed and unequal, a larger $|\varphi_j|$ corresponds to a larger tangential speed through the factor $1/\cos(\varphi_j/2)$.

\subsection{Turning-angle evolution and equalization}

We now derive an evolution equation for the turning angles. We then use this equation and the Gauss--Bonnet formula to show that the scheme promotes turning-angle equidistribution. We will show that turning-angle equidistribution implies a curvature-adaptive mesh distribution in Section~\ref{sec:curvature-mesh-distribution}.

\begin{lemma}[Turning-angle evolution]
\label{lem:angle-evolution}
For the solution of Eq.~\eqref{eq:semidiscrete}, the turning angles satisfy
\begin{equation} \label{eq:angle-evolution}
	\dot{\varphi}_j=2\left(\frac{y_{j+1}-y_j}{|\bm{h}_j|^2}+\frac{y_{j-1}-y_j}{|\bm{h}_{j-1}|^2}\right),
\end{equation}
where $y_j=\tan(\varphi_j/2)$.
\end{lemma}

\begin{proof}
When $\varphi_j\neq0$, Eqs.~\eqref{eq:edge-decomposition}, \eqref{eq:velocity-decomposition}, and \eqref{eq:velocity-components} give the nodal velocity projections onto the two adjacent edge normals:
\begin{equation} \label{eq:normal-projections}
	\begin{aligned}
		&\bm{v}_j \cdot \bm{n}_{j-1}=-s_ju_j+c_jw_j
		=-\frac{2}{|\bm{h}_{j-1}|}\tan\frac{\varphi_j}{2},\\
		&\bm{v}_j \cdot\bm{n}_j=s_ju_j+c_jw_j
		=-\frac{2}{|\bm{h}_j|}\tan\frac{\varphi_j}{2}.
	\end{aligned}
\end{equation}
If $\varphi_j=0$, then $s_j=0$. By Theorem~\ref{thm:nodal-velocity}~(i) we have $w_j=0$. Thus Eq.~\eqref{eq:normal-projections} also holds in this case.

Writing $\bm{\tau}_j=(\cos\theta_j,\sin\theta_j)^\top$ and $\bm{n}_j=(\sin\theta_j,-\cos\theta_j)^\top$, and differentiating with respect to time, we obtain
\begin{equation*}
    \dot{\bm{\tau}}_j=-\dot\theta_j\bm{n}_j.
\end{equation*}
Taking the inner product with $\bm{n}_j$ and using Eqs.~\eqref{eq:edge-frame} and \eqref{eq:normal-projections}, we obtain
\begin{equation*}
    \dot\theta_j=-\bm{n}_j\cdot\dot{\bm{\tau}}_j
    =-\frac{\bm{n}_j\cdot\dot{\bm{h}}_j}{|\bm{h}_j|}
    =-\frac{\bm{n}_j\cdot(\bm{v}_{j+1}-\bm{v}_j)}{|\bm{h}_j|}
    =\frac{2(y_{j+1}-y_j)}{|\bm{h}_j|^2}.
\end{equation*}
Here we used $\bm{n}_j\cdot\bm{h}_j=0$ in the second equality. The turning angle is the difference of adjacent direction angles modulo $2\pi$, so $\dot\varphi_j=\dot\theta_j-\dot\theta_{j-1}$. This yields Eq.~\eqref{eq:angle-evolution}.
\end{proof}

Applying the Gauss--Bonnet formula~\cite[Theorem~9.3]{lee1997riemannian} to the counterclockwise simple closed polygon $\Gamma_h(t)$ gives
\begin{equation} \label{eq:total-angle}
    \sum_{j=1}^{N}\varphi_j=2\pi.
\end{equation}
Thus, when the turning angles of $\Gamma_h(t)$ are equally distributed, each equals $2\pi/N$. We thus define a measure of deviation from the equal-turning-angle state by
\begin{equation} \label{eq:squared-deviation}
    \mathdutchcal{D}_{\mathrm{sq}}(t):=\sum_{j=1}^{N}\left(\varphi_j(t)-\frac{2\pi}{N}\right)^2.
\end{equation}
By definition, we have $\mathdutchcal{D}_{\mathrm{sq}}(t)\geq0$, and
\begin{equation*}
    \mathdutchcal{D}_{\mathrm{sq}}(t)=0
    \quad\Longleftrightarrow\quad
    \varphi_1(t)=\cdots=\varphi_N(t)=\frac{2\pi}{N}.
\end{equation*}

The following theorem shows that $\mathdutchcal{D}_{\mathrm{sq}}$ is a Lyapunov function of the dynamical system~\eqref{eq:semidiscrete}.
\begin{theorem}
\label{thm:angle-dissipation}
During the evolution of the dynamical system~\eqref{eq:semidiscrete}, the deviation function $ \mathdutchcal{D}_{\mathrm{sq}}$ satisfies
\begin{equation}
    \frac{\mathrm d}{\mathrm dt}\mathdutchcal{D}_{\mathrm{sq}}(t)\leq0.
\end{equation}
The equality holds if and only if $\varphi_1(t)=\cdots=\varphi_N(t)=2\pi/N$.
\end{theorem}

\begin{proof}
By differentiating Eq.~\eqref{eq:squared-deviation} and using Eq.~\eqref{eq:angle-evolution}, direct calculations lead to
\begin{equation*}
    \begin{aligned}
        \frac{\mathrm d}{\mathrm dt}\mathdutchcal{D}_{\mathrm{sq}}(t)
        &=\sum_{j=1}^{N}\frac{\partial\mathdutchcal{D}_{\mathrm{sq}}}{\partial\varphi_j}\dot\varphi_j
        =4\sum_{j=1}^{N}\left(\varphi_j-\frac{2\pi}{N}\right)
        \left(\frac{y_{j+1}-y_j}{|\bm{h}_j|^2}
        +\frac{y_{j-1}-y_j}{|\bm{h}_{j-1}|^2}\right)\\
        &=4\sum_{j=1}^{N}
        \left(\left(\varphi_j-\frac{2\pi}{N}\right)\frac{y_{j+1}-y_j}{|\bm{h}_j|^2}
        +\left(\varphi_{j+1}-\frac{2\pi}{N}\right)\frac{y_j-y_{j+1}}{|\bm{h}_j|^2}\right)\\
        &=-4\sum_{j=1}^{N}
        \frac{(\varphi_{j+1}-\varphi_j)(y_{j+1}-y_j)}{|\bm{h}_j|^2}\leq0.
    \end{aligned}
\end{equation*}
Here in the last inequality, we have used the strict monotonicity of $\tan(\cdot/2)$ on $(-\pi,\pi)$, which implies $(\varphi_{j+1}-\varphi_j)(y_{j+1}-y_j)\geq0$ for every $j$. If the turning angles are not all equal, then $(\varphi_{j+1}-\varphi_j)(y_{j+1}-y_j)>0$ for some $j$, and hence $\mathrm{d}\mathdutchcal{D}_{\mathrm{sq}}(t)/\mathrm{d}t<0$. By Eq.~\eqref{eq:total-angle}, we easily have
\begin{align*}
    \frac{\mathrm d}{\mathrm dt}\mathdutchcal{D}_{\mathrm{sq}}=0
    &\quad\Longleftrightarrow\quad
    \varphi_1=\cdots=\varphi_N=\frac{2\pi}{N}.
\end{align*}
\end{proof}

Theorem~\ref{thm:angle-dissipation} shows that $\mathdutchcal{D}_{\mathrm{sq}}$ is nonincreasing along the solution of Eq.~\eqref{eq:semidiscrete}. The decrease is strict whenever the turning angles are not all equal. The time derivative of $\mathdutchcal{D}_{\mathrm{sq}}$ vanishes if and only if all turning angles are equal, in which case $\mathdutchcal{D}_{\mathrm{sq}}$ attains its minimum value zero. These properties show that the  scheme~\eqref{eq:semidiscrete} tends to make the turning angles equally distributed. The nonnegativity and nonincrease of $\mathdutchcal{D}_{\mathrm{sq}}$ further imply the following corollary, which states that once the equal-distribution property is obtained, it will be preserved at later times.

\begin{corollary} 
\label{cor:equal-angles}
Suppose that the solution of Eq.~\eqref{eq:semidiscrete} satisfies $\varphi_1(t_*)=\cdots=\varphi_N(t_*)=2\pi/N$ at some $t_*\in[0,T]$. Then
\begin{equation*}
    \varphi_1(t)=\cdots=\varphi_N(t)=\frac{2\pi}{N},
    \qquad t_*\leq t\leq T.
\end{equation*}
\end{corollary}

\begin{proof}
By definition~\eqref{eq:squared-deviation}, $\mathdutchcal{D}_{\mathrm{sq}}(t_*)=0$. Theorem~\ref{thm:angle-dissipation} and the nonnegativity of $\mathdutchcal{D}_{\mathrm{sq}}$ then yield
\begin{equation*}
    0\leq \mathdutchcal{D}_{\mathrm{sq}}(t)\leq \mathdutchcal{D}_{\mathrm{sq}}(t_*)=0,
    \qquad t_*\leq t\leq T.
\end{equation*}
Thus $\mathdutchcal{D}_{\mathrm{sq}}(t)=0$ for $t\in[t_*,T]$. By the definition~\eqref{eq:squared-deviation} of $\mathdutchcal{D}_{\mathrm{sq}}$, this implies  $\varphi_j(t)=2\pi/N$ for every $j$ when $t\in[t_*,T]$.
\end{proof}

We can also establish the nonincrease of the maximum deviation from the equal-turning-angle state. Define
\begin{equation} \label{eq:max-deviation}
    \mathdutchcal{D}_{\max}(t):=\max_{1\leq j\leq N}\left|\varphi_j(t)-\frac{2\pi}{N}\right|.
\end{equation}

\begin{theorem} 
\label{thm:nonincre-maxnorm}
For the solution of Eq.~\eqref{eq:semidiscrete}, the maximum deviation function $   \mathdutchcal{D}_{\max}$ satisfies
\begin{equation} \label{eq:max-decay}
    \mathdutchcal{D}_{\max}(t_2)\leq \mathdutchcal{D}_{\max}(t_1),
    \qquad \hbox{for } 0\leq t_1\leq t_2\leq T.
\end{equation}
\end{theorem}

\begin{proof}
Since the function $\tan(\cdot/2)$ is strictly increasing on $(-\pi,\pi)$, Lemma~\ref{lem:angle-evolution} yields the following local extremum properties:
\begin{equation*}
    \begin{aligned}
        \varphi_j\geq\max\{\varphi_{j-1},\varphi_{j+1}\}
        &\quad\Longrightarrow\quad\dot\varphi_j\leq0,\\
        \varphi_j\leq\min\{\varphi_{j-1},\varphi_{j+1}\}
        &\quad\Longrightarrow\quad\dot\varphi_j\geq0.
    \end{aligned}
\end{equation*}
In particular, $\max_j\varphi_j(t)$ is nonincreasing and $\min_j\varphi_j(t)$ is nondecreasing. Notice that
 $  \mathdutchcal{D}_{\max}(t)=\max\left\{\max_j\varphi_j(t)-2\pi/N,\, 2\pi/N-\min_j\varphi_j(t)\right\}$.
Thus $\mathdutchcal{D}_{\max}(t)$ is nonincreasing, which proves Eq.~\eqref{eq:max-decay}.
\end{proof}

\subsection{Curvature-adaptive mesh distribution}
\label{sec:curvature-mesh-distribution}

Finally, we relate the angular equalization mechanism to the mesh distribution property. For a smooth curve $\Gamma$, let $\theta(s)$ denote the direction angle of the unit tangent $\bm{\tau}(s)$, represented as a function of arc length $s$. By the simple geometric relation $\kappa=\partial_s\theta$~\cite{tumpach2017quotient}, we have 
\begin{equation*}
    \theta(s_2)-\theta(s_1)=\int_{s_1}^{s_2}\kappa(s)\,\mathrm ds.
\end{equation*}
Motivated by this equation, we define the discrete  curvature at a vertex $\bm{q}_j$ on a polygonal curve (cf.~\cite{saba2014curvature}) by
$\bar\kappa_j:=\frac{\varphi_j}{\Delta s_j} =\frac{2\varphi_j}{|\bm{h}_{j-1}|+|\bm{h}_j|}.$
Here $\varphi_j=\theta_j-\theta_{j-1}$ is the signed turning angle (see Fig.~\ref{fig:local-basis}), and $\Delta s_j=(|\bm h_{j-1}|+|\bm h_j|)/2$ is the average edge length. By definition, we have 
\begin{equation*}
\varphi_j=\bar\kappa_j\Delta s_j.
\end{equation*}
From this equation, we can see that the equidistribution of the turning angles implies that the average edge length $\Delta s_j$ is inversely proportional to the magnitude of the discrete  curvature. Theorems~\ref{thm:angle-dissipation} and~\ref{thm:nonincre-maxnorm} show that our scheme promotes turning-angle equidistribution. Together with the inverse relation above, these results explain why the vertices of the polygonal curve calculated by our scheme naturally tend to concentrate in regions of larger curvature magnitude.

\begin{remark}
For the fully discrete scheme~\eqref{eq:fully-discrete}, corresponding theoretical results on angular equalization and exact preservation of equal turning angles have not been established here. Numerical experiments nevertheless show that the fully discrete scheme promotes turning-angle equidistribution and approximately preserves the equal-turning-angle state once attained.
\end{remark}

\section{Numerical Experiments} 

In this section, we present numerical experiments to demonstrate the accuracy, efficiency and curvature adaptivity of the scheme~\eqref{eq:fully-discrete}. These experiments also verify the theoretical results established in the previous sections. Comparisons with the BGN scheme show that the curvature-adaptive scheme yields smaller geometric errors, especially when the initial curves have regions of large curvature magnitude, and maintains an ordered mesh even at very small time steps. 

\subsection{Evolution of a flower-shaped curve}

We consider a flower-shaped initial curve $\Gamma(0)$  parametrized by
\begin{equation} 
	\x_0(\alpha) = (2 - 1.9^{\sin(5\alpha)})(\cos\alpha, \sin\alpha)^\top,\quad 0\leq \alpha \leq 2\pi.
\end{equation}
Here $\alpha$ is the counterclockwise angle between the positive $x$-axis and the position vector.  The initial curve is discretized by a polygon $\Gamma_h^0$ with vertices $\bm{q}_j^0=\x_0(2\pi(j-1)/N)$, $j=1,\ldots,N$. We use both the BGN scheme and the curvature-adaptive scheme \eqref{eq:fully-discrete} to calculate the evolution of  $\Gamma_h^0$. 

\begin{figure}[htbp]
\centering
\begin{tabular}{cc}
\small Curvature-adaptive scheme & \small BGN scheme \\
\subfloat[$t=0$]{\includegraphics[width=4.3cm]{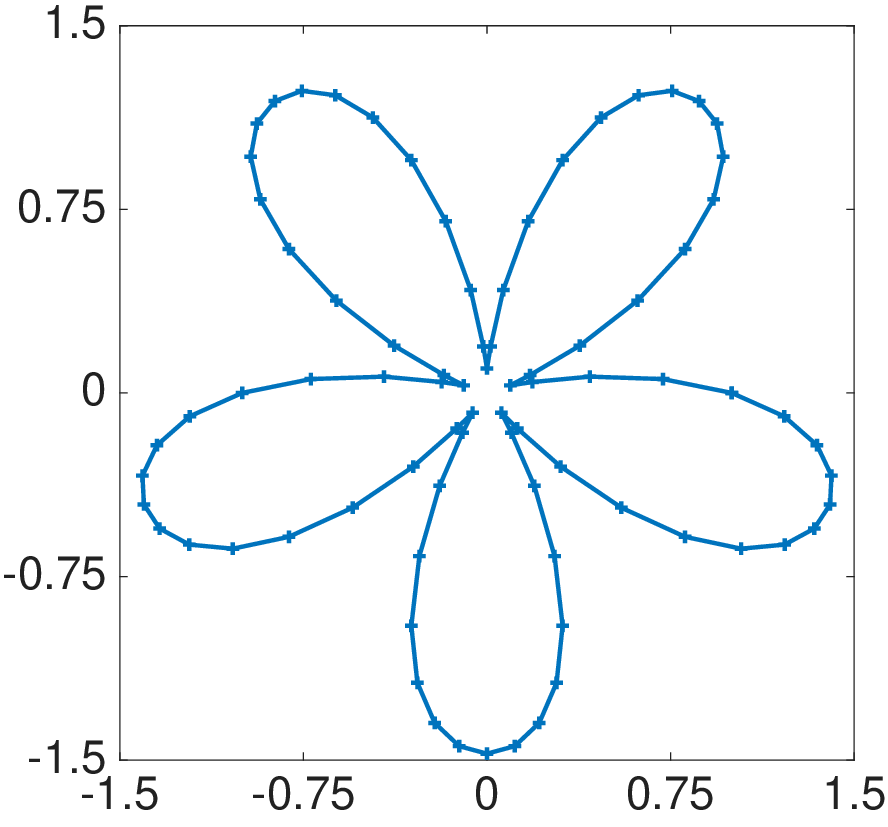}} &
\subfloat[$t=0$]{\includegraphics[width=4.3cm]{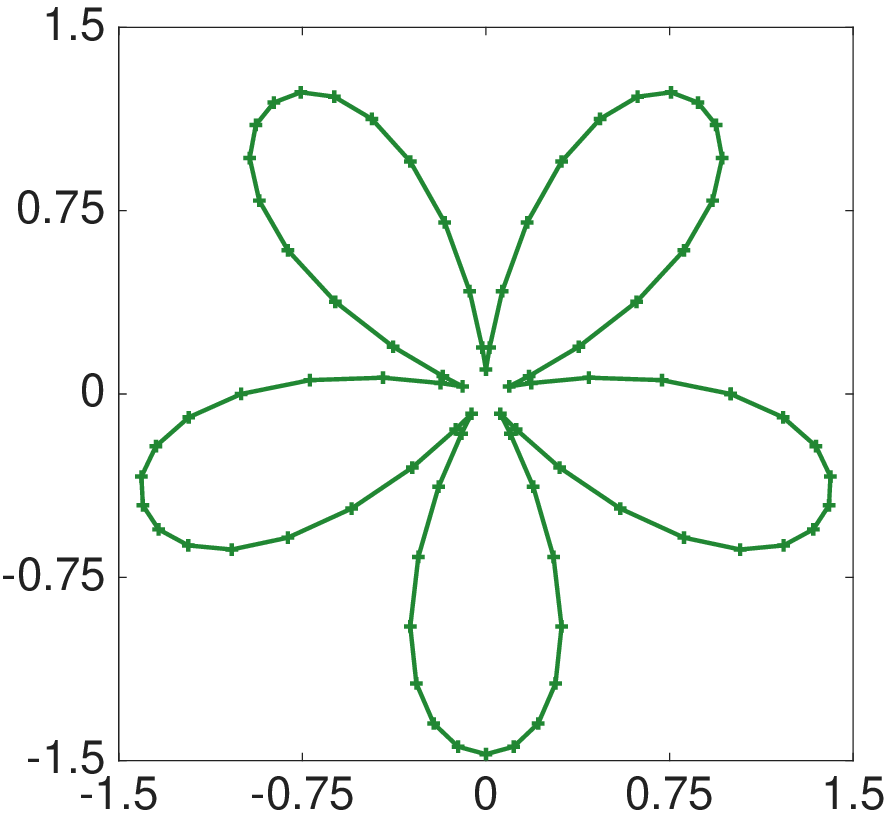}} \\
\subfloat[$t=0.002$]{\includegraphics[width=4.3cm]{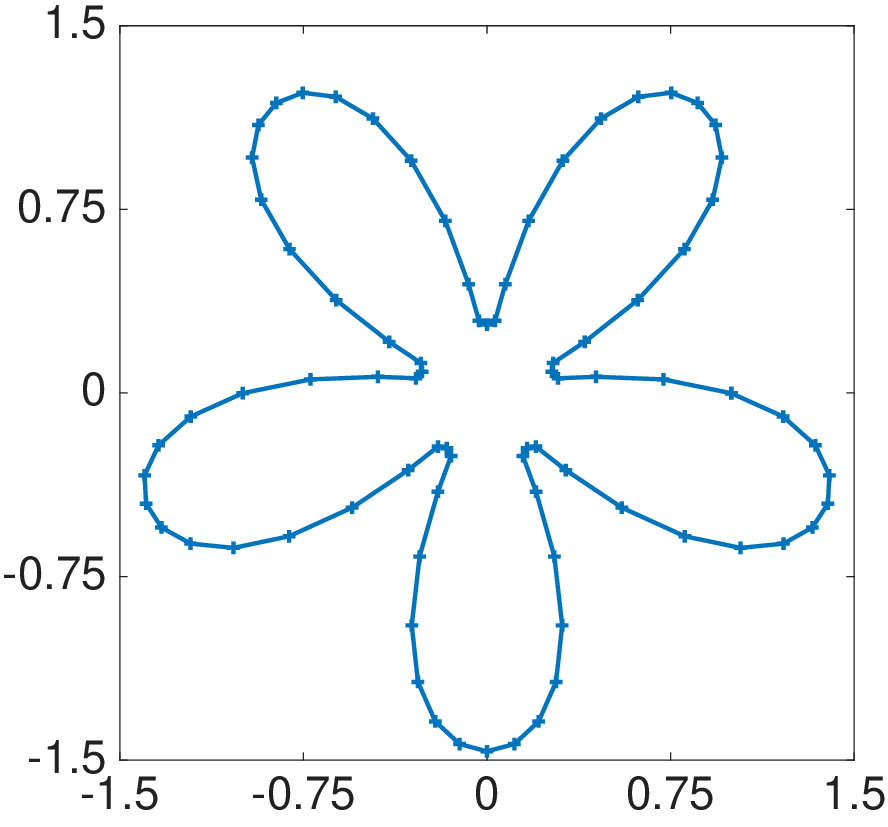}} &
\subfloat[$t=0.002$]{\includegraphics[width=4.3cm]{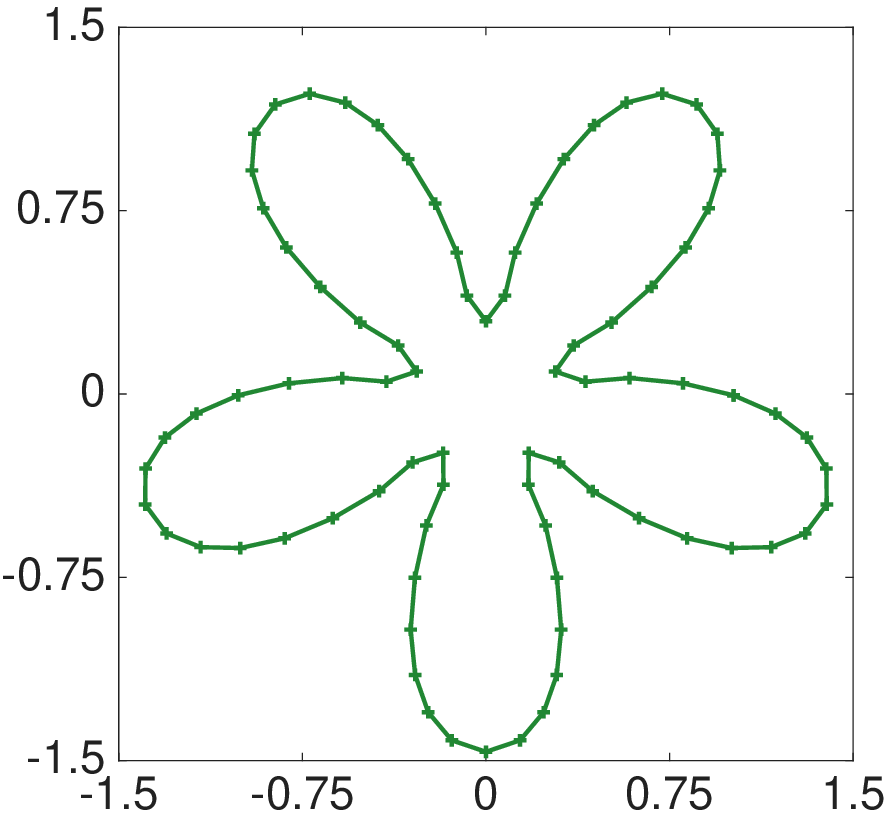}} \\
\subfloat[$t=0.01$]{\includegraphics[width=4.3cm]{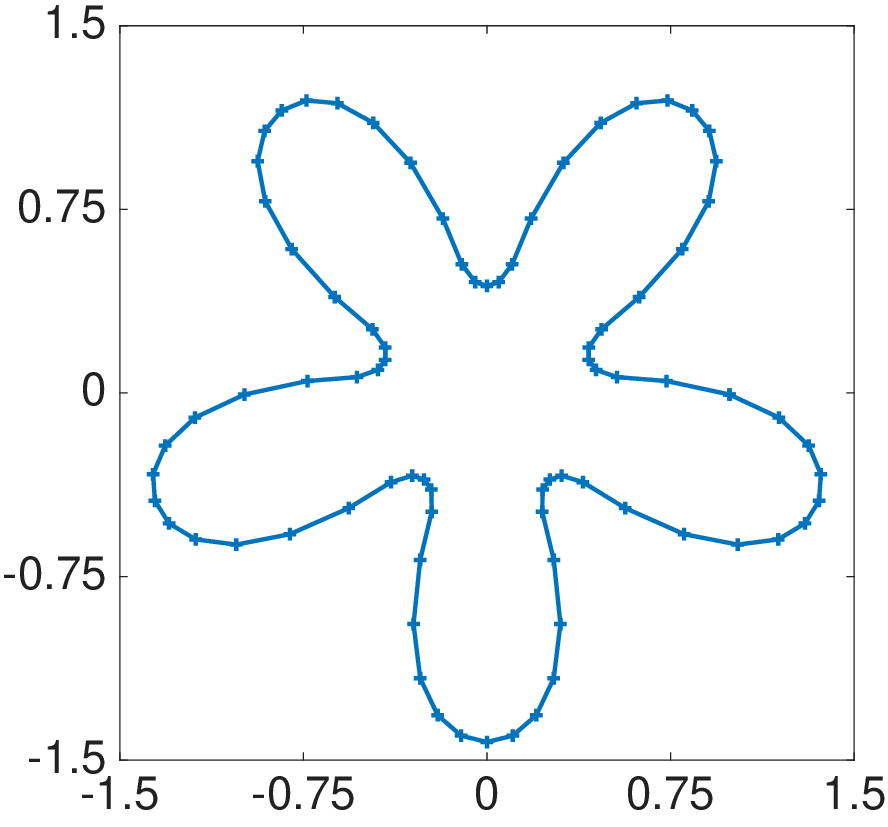}} &
\subfloat[$t=0.01$]{\includegraphics[width=4.3cm]{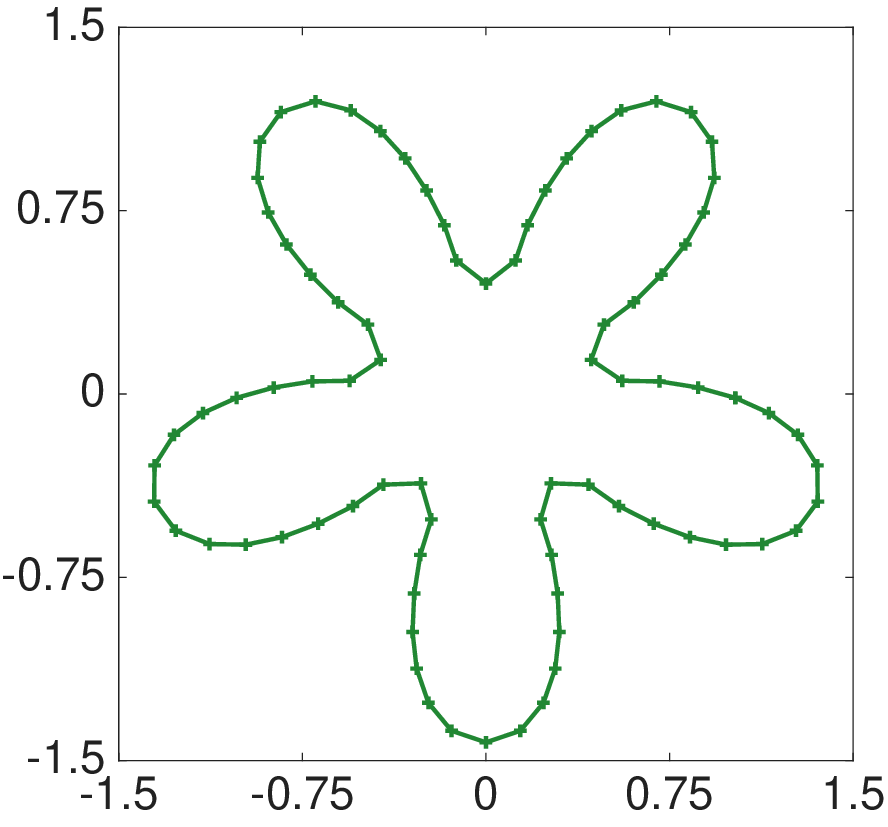}} \\
\subfloat[$t=0.02$]{\includegraphics[width=4.3cm]{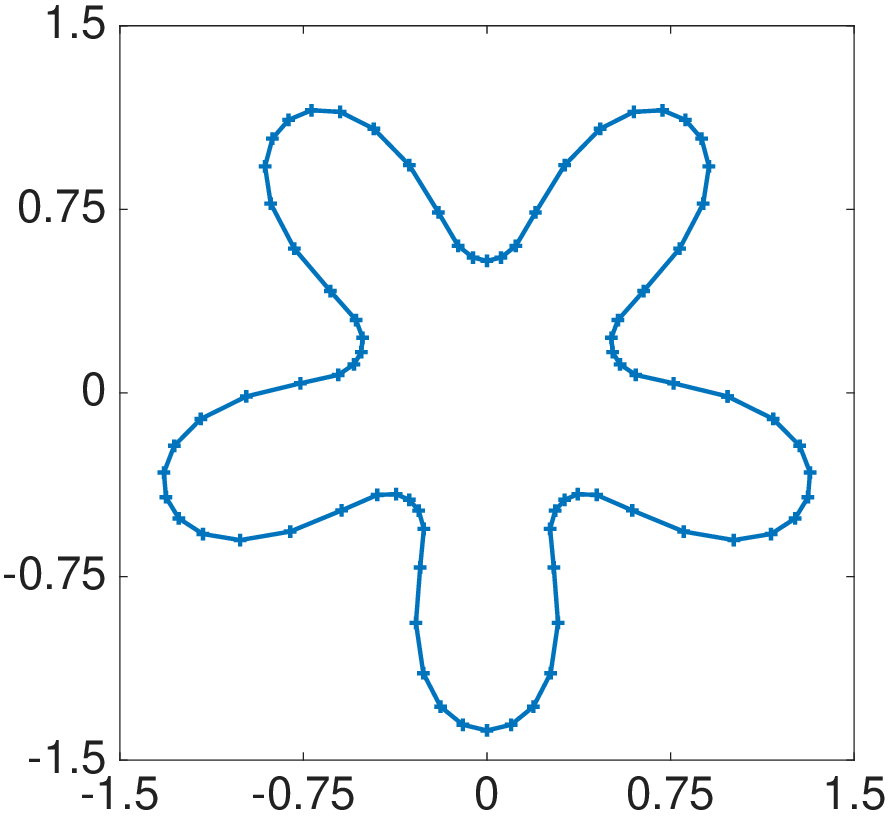}} &
\subfloat[$t=0.02$]{\includegraphics[width=4.3cm]{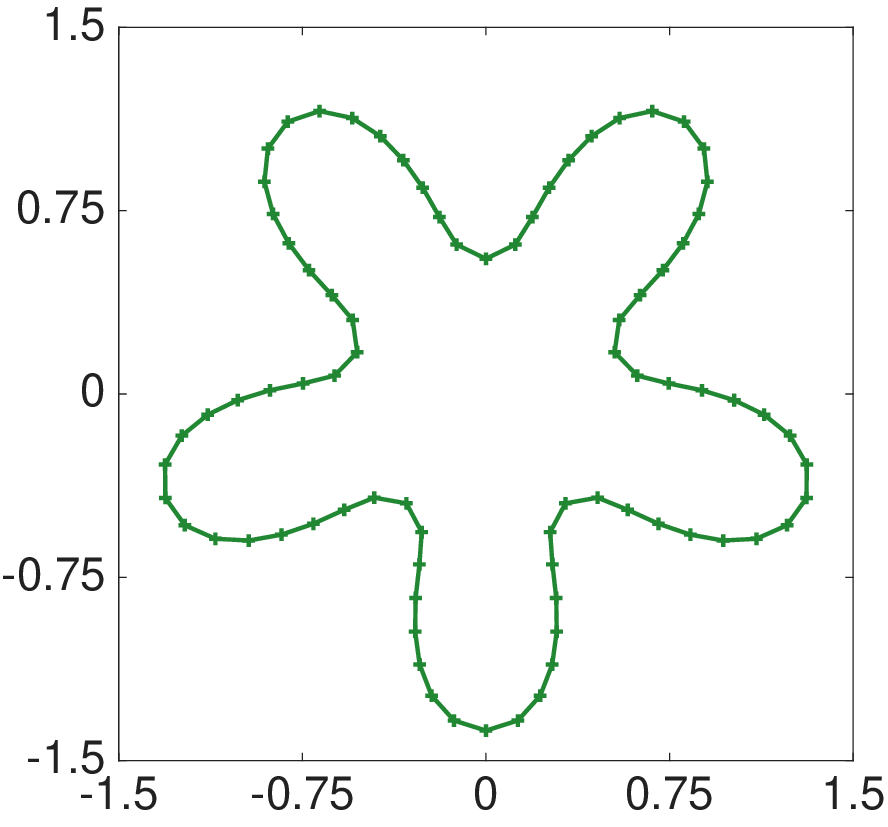}} \\
\end{tabular}
\caption{Evolution and vertex distributions of the flower-shaped curve using the curvature-adaptive scheme (left) and the BGN scheme (right) ($N=80$, $\Delta t=5\times10^{-5}$). Plus signs mark the vertices.}
\label{fig:flower-evolution}
\end{figure}

\emph{Evolution and mesh redistribution.} We simulate the  evolution of this curve over $0\leq t\leq0.02$ using $N=80$ and $\Delta t=5\times10^{-5}$. Fig.~\ref{fig:flower-evolution} shows that the curvature-adaptive scheme concentrates vertices in the central concave regions of large curvature magnitude, giving finer local resolution. However, the BGN scheme tends to equalize edge lengths and distributes fewer vertices in these regions, leaving the central concave parts less well resolved.

\begin{figure}[htbp]
	\centering
	\subfloat[Curve length and approximate discrete energy of the curvature-adaptive scheme]{%
		\includegraphics[width=0.48\linewidth]{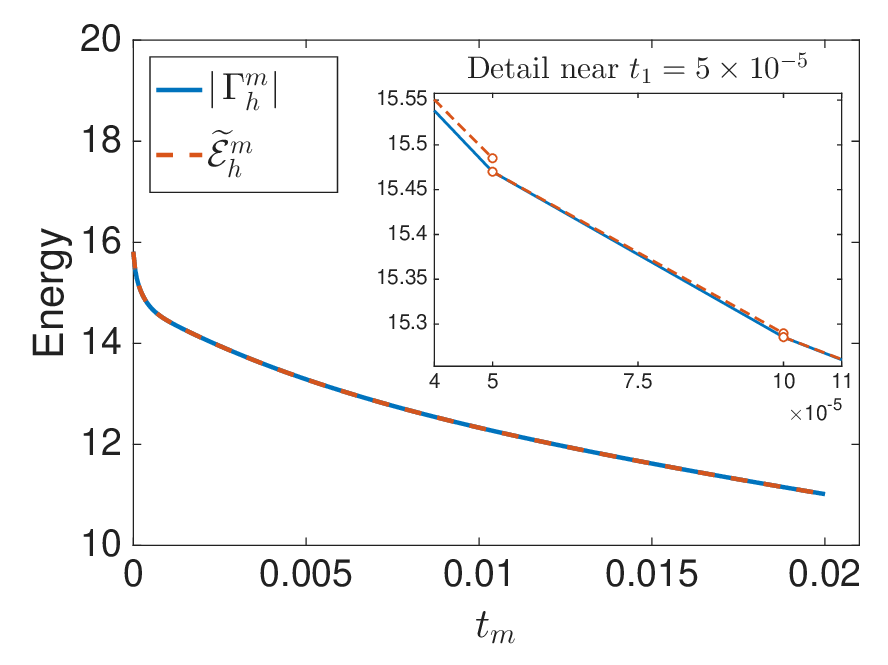}%
		\label{fig:flower-energy}%
	}%
	\subfloat[Deviation from equal turning angles]{%
		\includegraphics[width=0.48\linewidth]{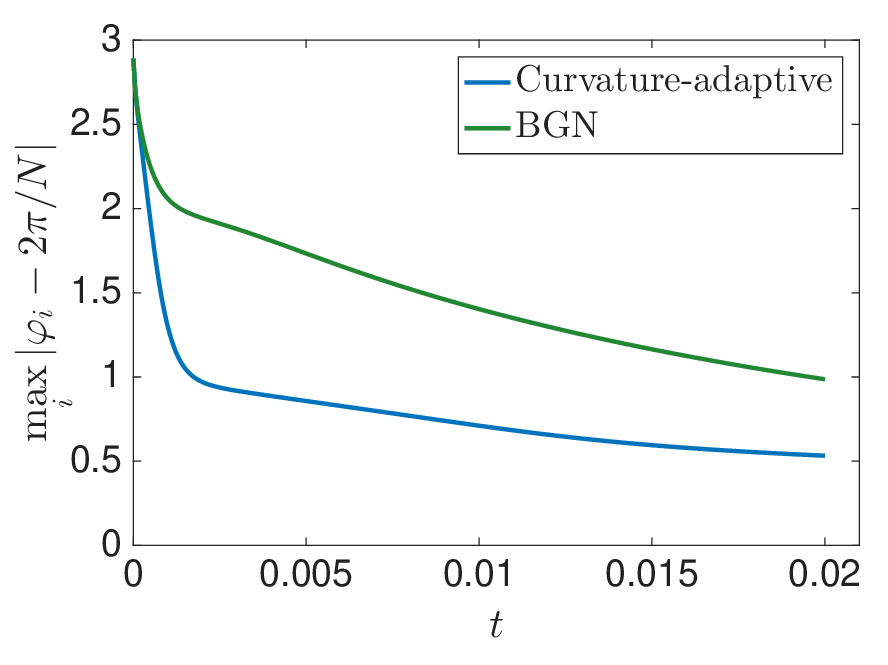}%
		\label{fig:flower-angles}%
	}
	\caption{Length decay and turning-angle evolution for the flower-shaped curve ($N=80$, $\Delta t=5\times10^{-5}$).}
\end{figure}

Fig.~\ref{fig:flower-energy} shows that the curve length and approximate discrete energy decrease for the curvature-adaptive scheme, in agreement with Theorem~\ref{thm:energy-stability}. The two quantities remain close throughout the computation. The enlarged view shows the approximate discrete energy above the corresponding curve length, illustrating the upper bound in Lemma~\ref{lem:energy-bound}~(iii). Fig.~\ref{fig:flower-angles} compares the maximum deviation from the equal-turning-angle state $\mathdutchcal{D}_{\max}$, defined by~\eqref{eq:max-deviation}, for the two schemes. The curvature-adaptive scheme gives smaller deviations during the evolution, and its decreasing deviation indicates a tendency toward equal turning angles.

\emph{Spatial errors and convergence rates.} We next assess spatial accuracy and convergence with a fixed time step $\Delta t=10^{-6}$. This time step is sufficiently small that temporal discretization errors are negligible compared with spatial errors. Both schemes are tested with $N=80$, $160$, $320$, $640$, and $1280$. We use a common reference solution computed by the BGN scheme with $N_{\mathrm{ref}}=10000$ and $\Delta t_{\mathrm{ref}}=10^{-8}$. At $t_m=0.01$, we measure the geometric error by the Hausdorff distance~\cite{bai2011polyline} between the numerical polygon $\Gamma_h^m$ and the reference polygon $\Gamma_{\mathrm{ref}}$:
\begin{equation} 
	\mathrm{error}_H:=\max\left\{
	\max_{\bm{p}\in\Gamma_h^m}\min_{\bm{q}\in\Gamma_{\mathrm{ref}}}|\bm{p}-\bm{q}|,
	\max_{\bm{q}\in\Gamma_{\mathrm{ref}}}\min_{\bm{p}\in\Gamma_h^m}|\bm{q}-\bm{p}|
	\right\}.
\end{equation}
Let $\mathrm{error}_H^{(k)}$ denote this error for vertex count $N_k$. The observed spatial convergence order is
\begin{equation} 
    \operatorname{order}_k
    =\frac{\ln\bigl(\mathrm{error}_H^{(k-1)}/\mathrm{error}_H^{(k)}\bigr)}
    {\ln(N_k/N_{k-1})}.
\end{equation}

\begin{table}[htbp]
	\centering
	\caption{Hausdorff errors and convergence orders for the flower-shaped curve at $t_m=0.01$, with $\Delta t=10^{-6}$ for both schemes.}
	\label{tab:flower-errors}
	\begin{tabular}{c cc cc}
		\hline
		& \multicolumn{2}{c}{Curvature-adaptive scheme} & \multicolumn{2}{c}{BGN scheme} \\
		\cline{2-3}\cline{4-5}
		$N$ & $\mathrm{error}_H$ & Order & $\mathrm{error}_H$ & Order \\
		\hline
		80   & $8.3683\times10^{-3}$ & --   & $3.3107\times10^{-2}$ & --   \\
		160  & $2.0931\times10^{-3}$ & 2.00 & $1.7234\times10^{-2}$ & 0.94 \\
		320  & $5.2294\times10^{-4}$ & 2.00 & $5.4808\times10^{-3}$ & 1.65 \\
		640  & $1.3032\times10^{-4}$ & 2.00 & $1.0933\times10^{-3}$ & 2.33 \\
		1280 & $3.2270\times10^{-5}$ & 2.01 & $2.8707\times10^{-4}$ & 1.93 \\
		\hline
	\end{tabular}
\end{table}

Tab.~\ref{tab:flower-errors} shows second-order spatial convergence for the curvature-adaptive scheme from the first refinement. The BGN convergence rate is initially below second order and approaches second order under further refinement. The curvature-adaptive errors are smaller at every tested vertex count and are approximately one tenth of the BGN errors after refinement. With $N=320$, the curvature-adaptive error is already below $10^{-3}$, while the BGN error does not fall below this threshold until $N=1280$ among the tested meshes. Thus, the same error tolerance can be attained with fewer vertices using the curvature-adaptive scheme.

\begin{figure}[htbp]
	\centering
	\subfloat[Curvature-adaptive scheme]{
		\includegraphics[width=2.3in]{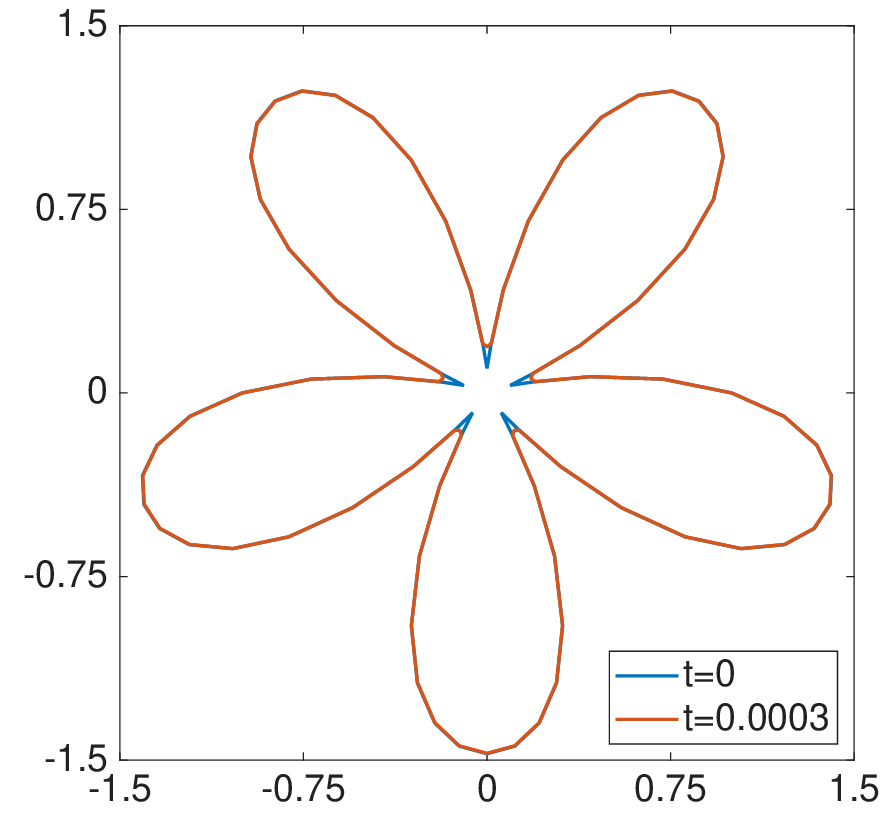}
		\label{fig:flower-adaptive-small-step}
	} 
	\subfloat[BGN scheme]{
		\includegraphics[width=2.3in]{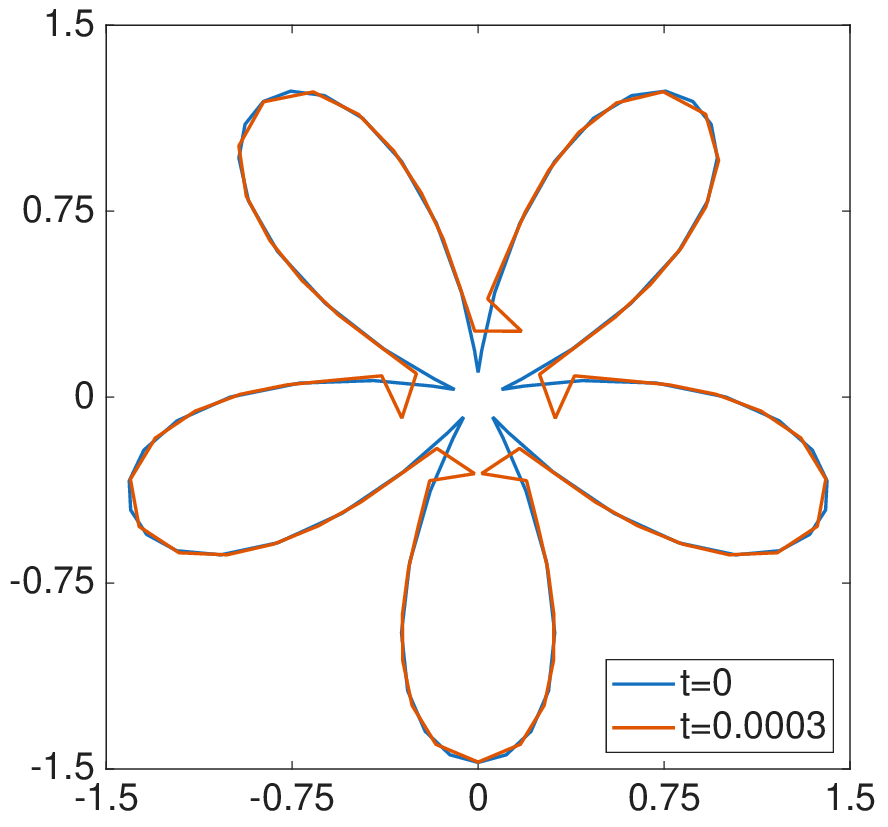}
		\label{fig:flower-bgn-small-step}
	}
	\caption{Comparison of the polygonal curves at $t=0$ and $t=3\times10^{-4}$ for the two schemes ($N=80$, $\Delta t=10^{-7}$).}
\end{figure}

\emph{Mesh behavior with a small time step.} With $N=80$ and $\Delta t=10^{-7}$, Fig.~\ref{fig:flower-bgn-small-step} shows abnormal motion of the five central vertices of the polygon computed by the BGN scheme, resulting in mesh distortion. Under the same parameter settings, the curvature-adaptive scheme maintains an ordered vertex configuration, as shown in Fig.~\ref{fig:flower-adaptive-small-step}. It seems that the BGN scheme's tendency toward equal edge lengths is stronger at very small time steps. The resulting redistribution may reduce the nodal density near the five central indentations while their curvature magnitude remains large. This loss of local resolution may contribute to the observed abnormal vertex motion. These results show that the curvature-adaptive scheme maintains an ordered mesh even at very small time steps.

\subsection{Evolution of the Angenent oval}

To further test preservation of equal turning angles, we compute the evolution of the Angenent oval under mean curvature flow. The initial shape is convex so that we can choose an initial discretization of the curve with equal turning angles.

The evolution of the Angenent oval  has the following explicit parametrization for a time parameter $\tau<0$~\cite{BourniLangfordTinaglia2021}:
\begin{equation} 
	\x(\theta,\tau)=
	\begin{pmatrix}
		\displaystyle \arctan\!\left(
		\frac{\sin\theta}{\sqrt{\cos^2\theta+b(\tau)^2}}
		\right)\\
		\displaystyle \log\!\left(
		\frac{b(\tau)}{\sqrt{\cos^2\theta+b(\tau)^2}+\cos\theta}
		\right)
	\end{pmatrix},
	\qquad b(\tau)=\frac{1}{\sqrt{e^{-2\tau}-1}}>0.
\end{equation}
Here $\theta$ is the direction angle of the unit tangent. We choose $\x_0(\theta)=\x(\theta,-3)$ as the initial parametrization and set $t=\tau+3$. The exact evolution is then
\begin{equation*}
    \Gamma(t)=\{\x(\theta,t-3):0\leq\theta<2\pi\},
    \qquad 0\leq t<3.
\end{equation*}
We choose the vertices of the initial discrete curve $\Gamma_h^0$ on the exact initial curve $\Gamma(0)$ so that the discrete turning angles are equal. Both schemes start from this polygon $\Gamma_h^0$ with $N=80$ and $\Delta t=10^{-5}$.

\begin{figure}[htbp]
\centering
\begin{tabular}{cccc}
\multicolumn{4}{c}{\small Curvature-adaptive scheme} \\
\subfloat[$t=0$]{\includegraphics[width=\dimexpr\linewidth/4-2\tabcolsep\relax]{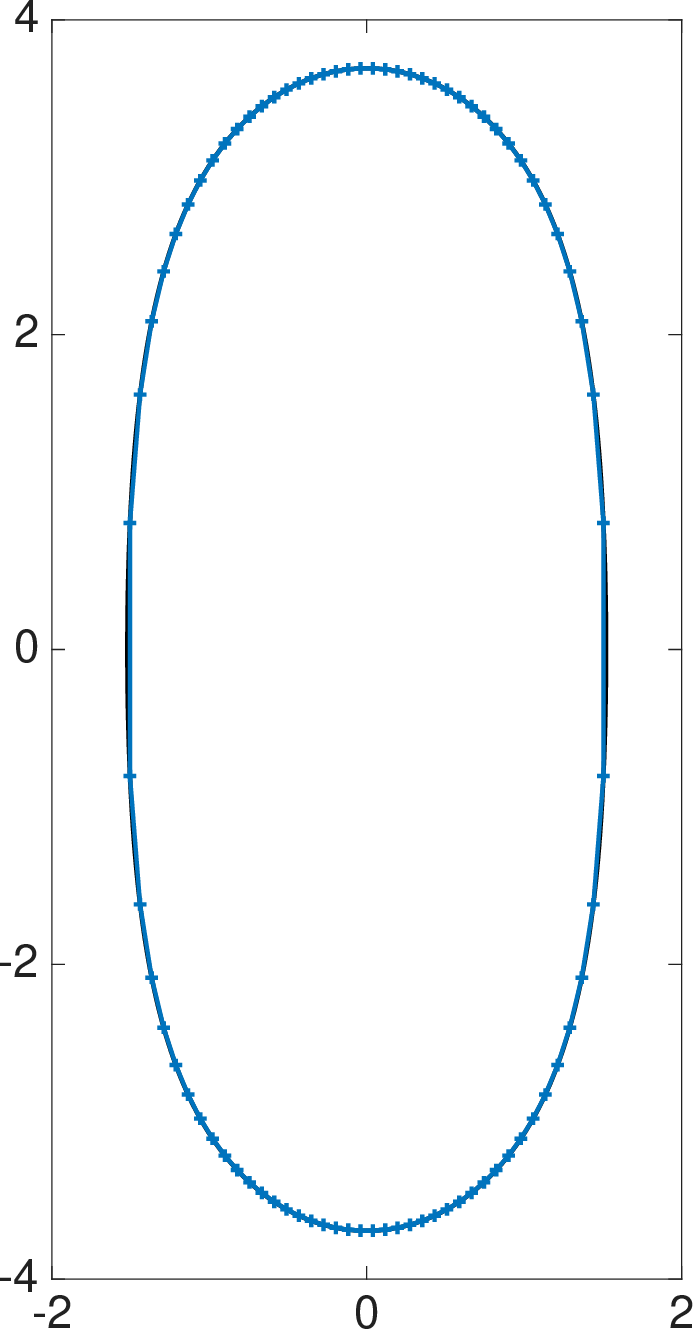}} &
\subfloat[$t=0.9$]{\includegraphics[width=\dimexpr\linewidth/4-2\tabcolsep\relax]{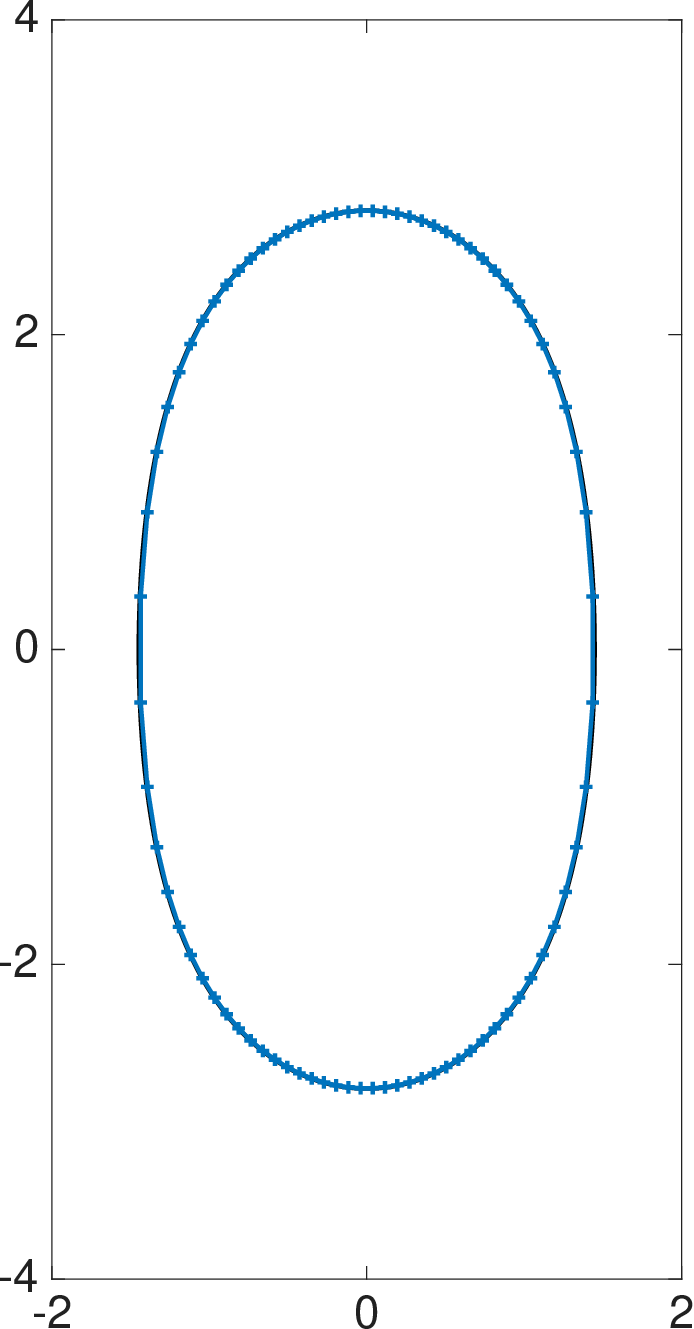}} &
\subfloat[$t=1.8$]{\includegraphics[width=\dimexpr\linewidth/4-2\tabcolsep\relax]{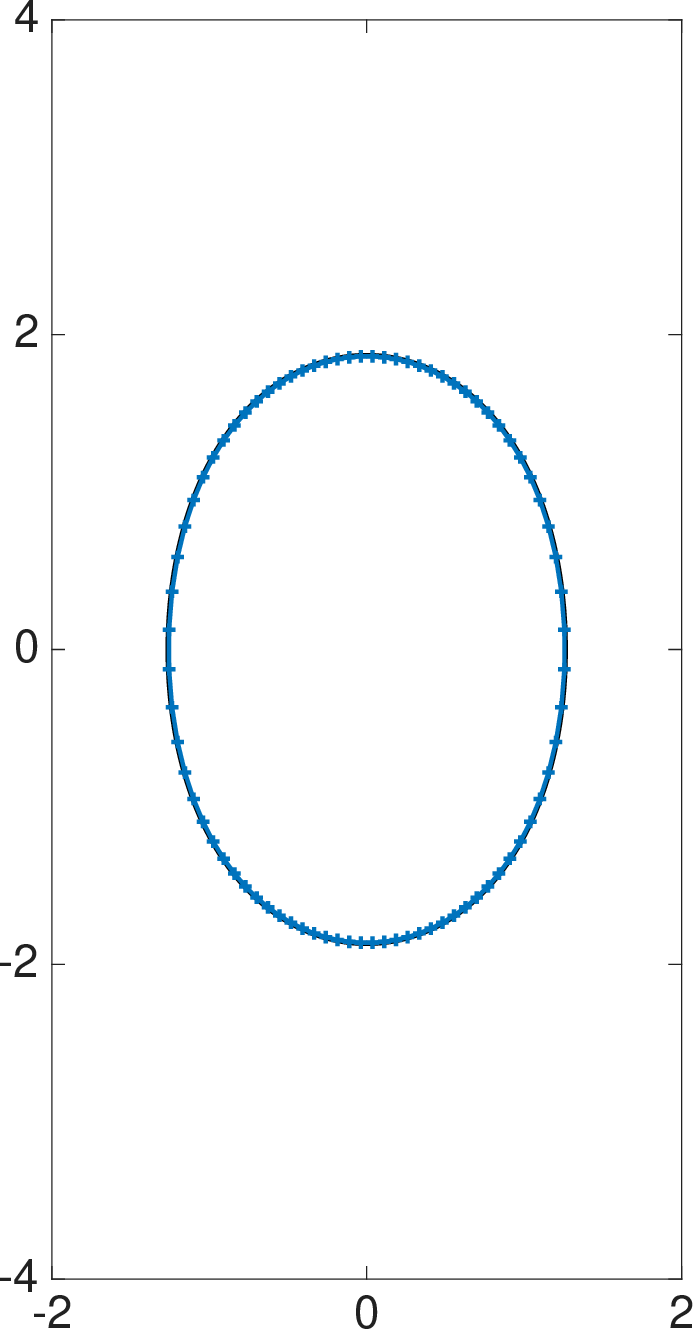}} &
\subfloat[$t=2.7$]{\includegraphics[width=\dimexpr\linewidth/4-2\tabcolsep\relax]{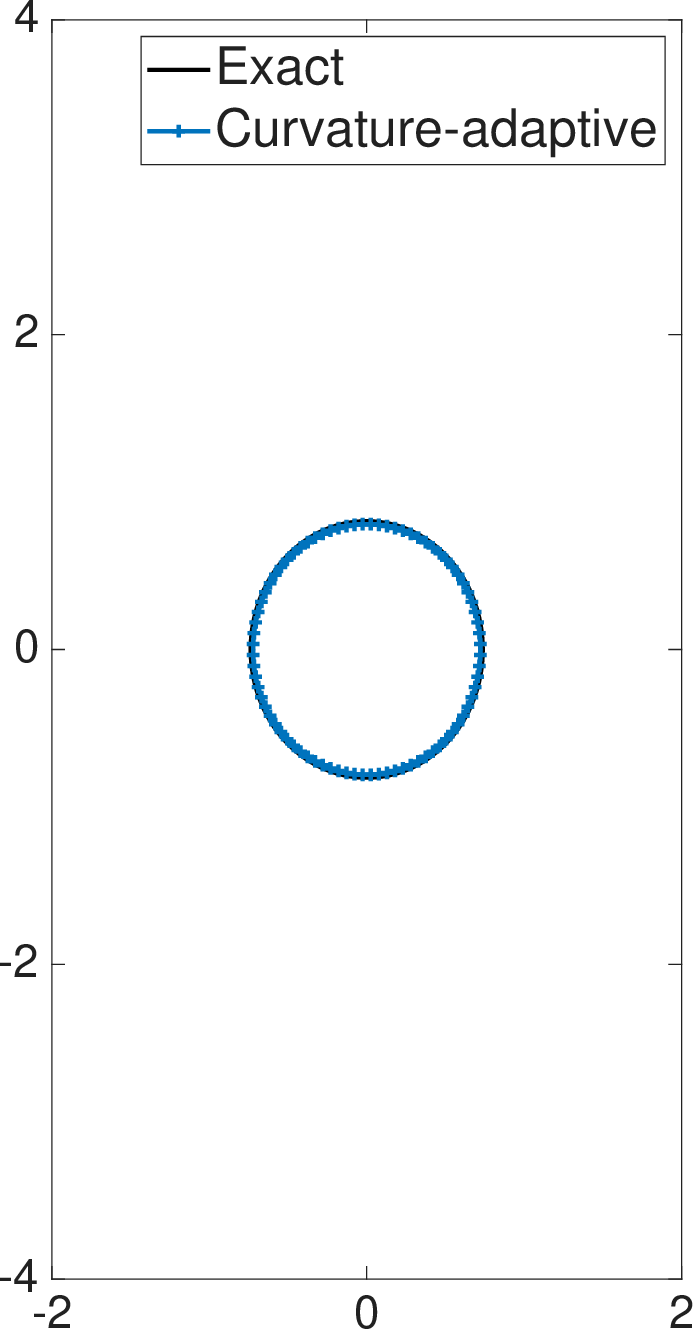}} \\
\multicolumn{4}{c}{\small BGN scheme} \\
\subfloat[$t=0$]{\includegraphics[width=\dimexpr\linewidth/4-2\tabcolsep\relax]{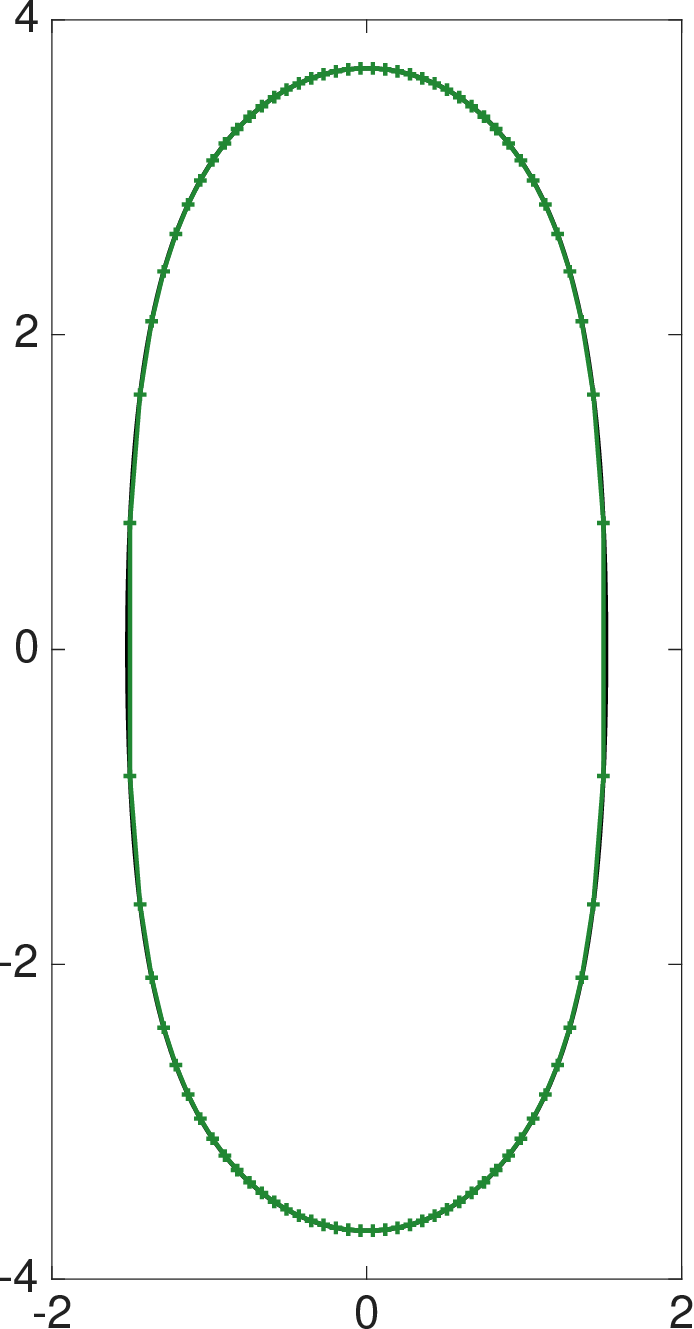}} &
\subfloat[$t=0.9$]{\includegraphics[width=\dimexpr\linewidth/4-2\tabcolsep\relax]{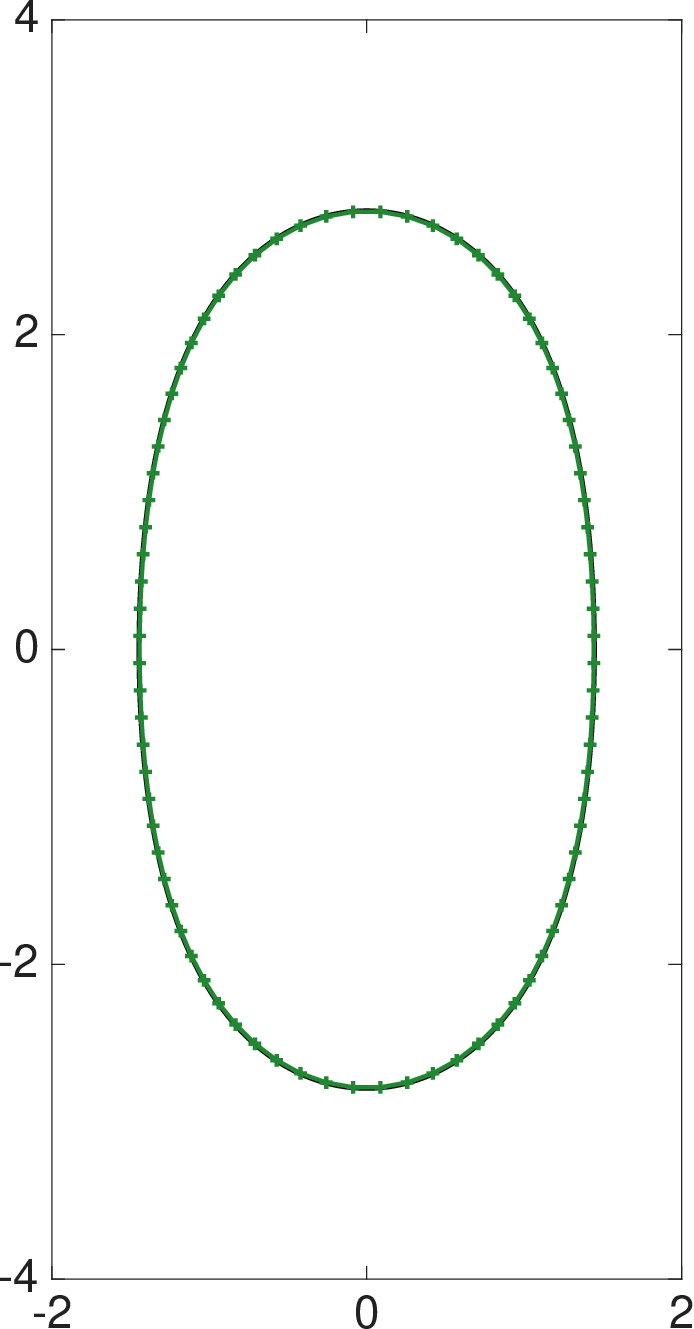}} &
\subfloat[$t=1.8$]{\includegraphics[width=\dimexpr\linewidth/4-2\tabcolsep\relax]{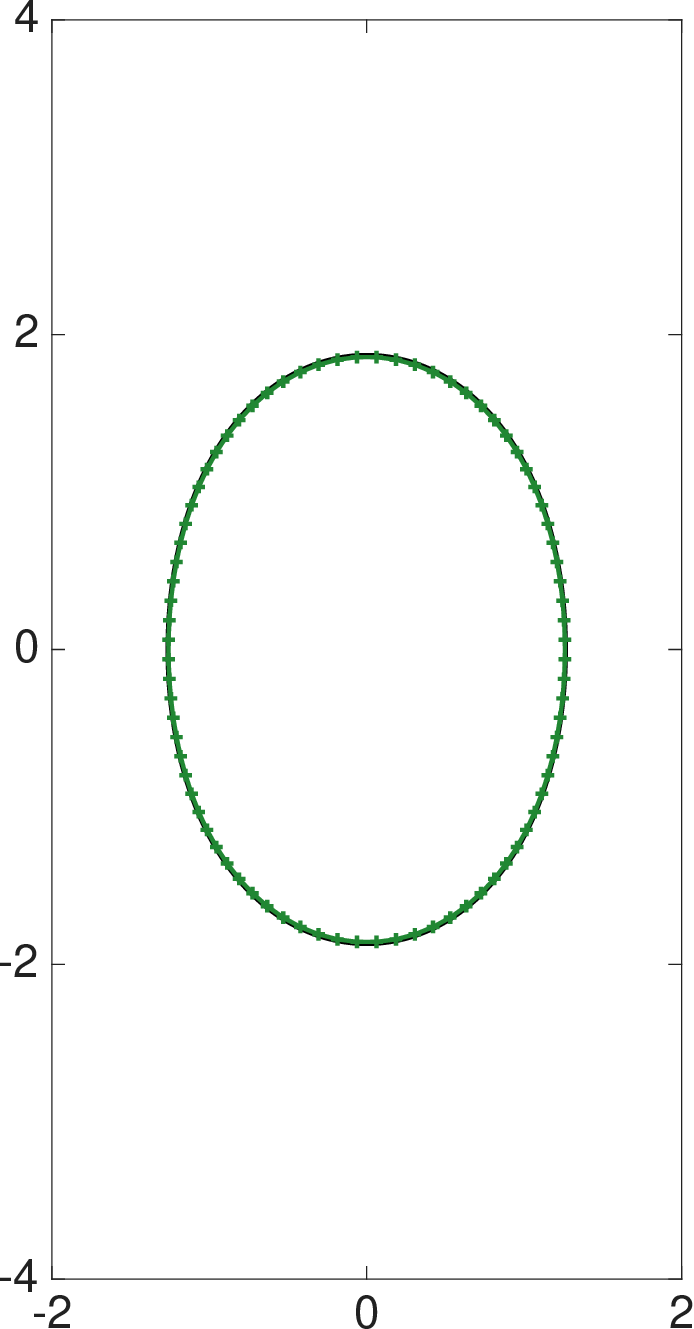}} &
\subfloat[$t=2.7$]{\includegraphics[width=\dimexpr\linewidth/4-2\tabcolsep\relax]{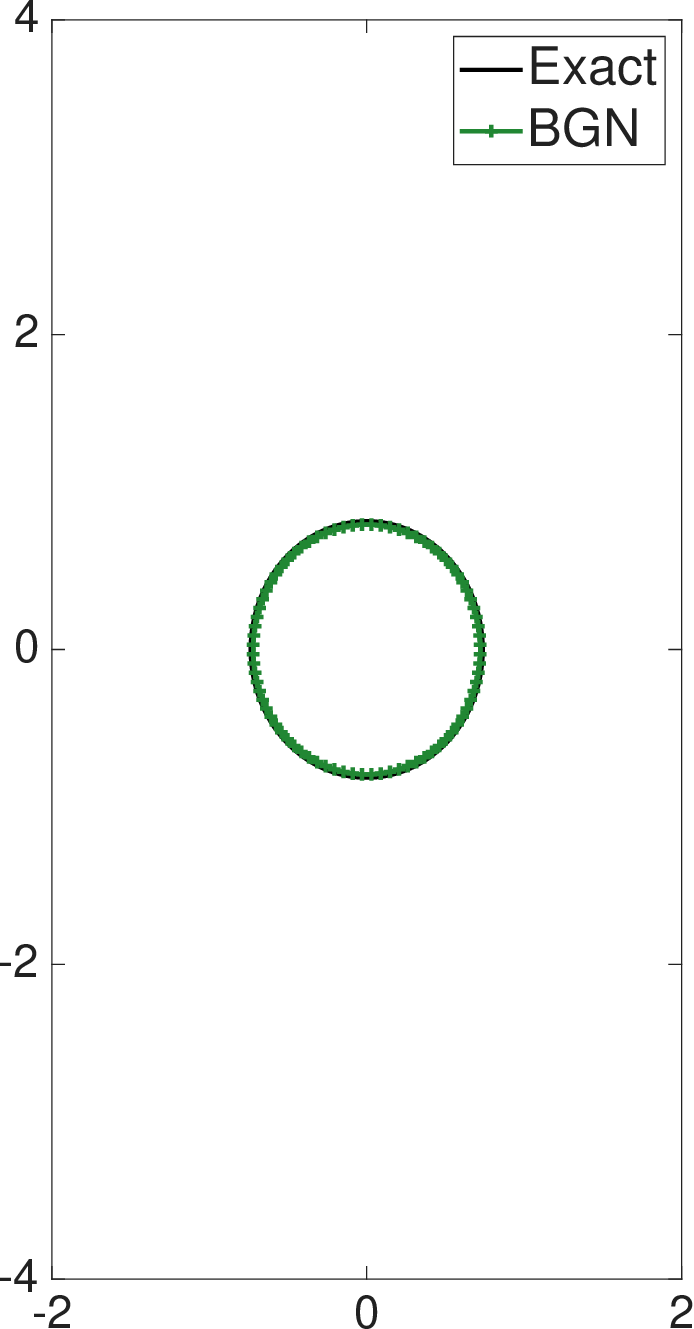}} \\
\end{tabular}
\caption{Evolution and vertex distributions of the Angenent oval using the curvature-adaptive scheme (top) and the BGN scheme (bottom) ($N=80$, $\Delta t=10^{-5}$). Black curves show the exact solution; plus signs mark the vertices.}
\label{fig:angenent-evolution}
\end{figure}

Fig.~\ref{fig:angenent-evolution} shows that the Angenent oval shrinks and gradually approaches a circular shape under mean curvature flow. As seen in the figure, both schemes closely follow the exact evolution. The snapshots also show that the curvature-adaptive scheme maintains a denser nodal distribution near the two tips, where the curvature magnitude is large, whereas the BGN scheme redistributes vertices toward equal edge lengths.

\begin{figure}[htbp]
\centering
\subfloat[Curve length and approximate discrete energy of the curvature-adaptive scheme]{%
    \includegraphics[width=0.48\linewidth]{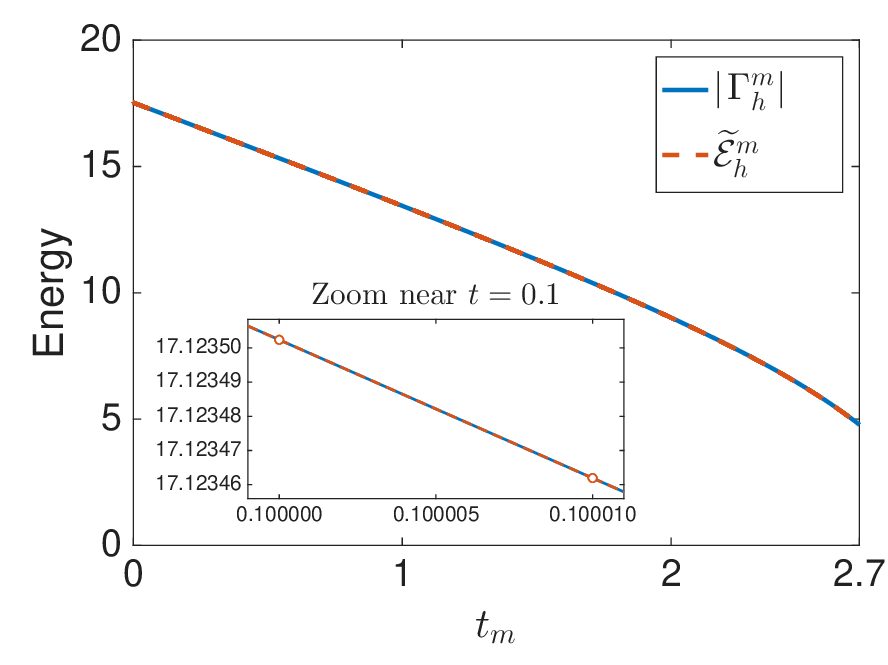}%
    \label{fig:angenent-energy}%
}%
\subfloat[Deviation from equal turning angles]{%
    \includegraphics[width=0.48\linewidth]{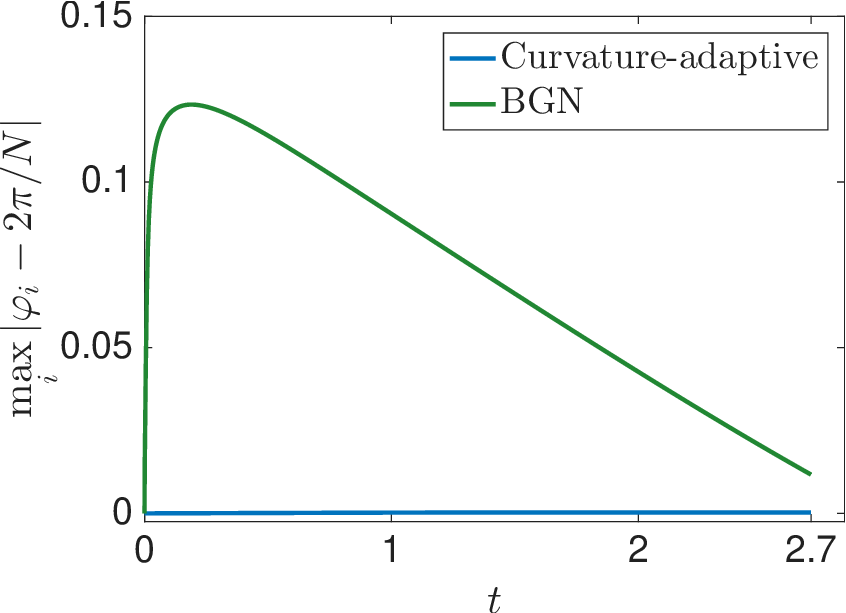}%
    \label{fig:angenent-angles}%
}
\caption{Length decay and turning-angle evolution for the Angenent oval ($N=80$, $\Delta t=10^{-5}$).}
\end{figure}

Fig.~\ref{fig:angenent-energy} shows the decay of the curve length and approximate discrete energy for the curvature-adaptive scheme. Fig.~\ref{fig:angenent-angles} shows that the curvature-adaptive scheme approximately preserves the initial equal-turning-angle distribution throughout the computation, consistent with Corollary~\ref{cor:equal-angles}. In contrast, the BGN scheme develops larger deviations from equal turning angles.

\subsection{Evolution of a spiral-shaped curve}

Finally, we choose a spiral as the initial curve, parametrized by~\cite{ChoppSethian1993}:
\begin{equation} 
    \x_0(\beta)=
    \left(10e^{-g(\beta)}+\frac12\cos\beta\right)
    \begin{pmatrix}
        \cos\!\left(25\arctan g(\beta)\right)\\
        \sin\!\left(25\arctan g(\beta)\right)
    \end{pmatrix},
    \quad g(\beta)=1+\frac12\sin\beta.
\end{equation}
Here $0\leq\beta\leq2\pi$. Both schemes start from the same polygon $\Gamma_h^0$, with vertices $\bm{q}_j^0=\x_0(2\pi(j-1)/N)$, $j=1,\ldots,N$. Under mean curvature flow, both tips retract along the spiral, and the winding structure gradually disappears. The curve subsequently becomes convex and approaches a circular shape as it shrinks to a point.

\begin{figure}[htbp]
\centering
\begin{tabular}{ccc}
\multicolumn{3}{c}{\small Curvature-adaptive scheme} \\
\subfloat[$t=0$]{\includegraphics[width=\dimexpr\linewidth/3-2\tabcolsep\relax]{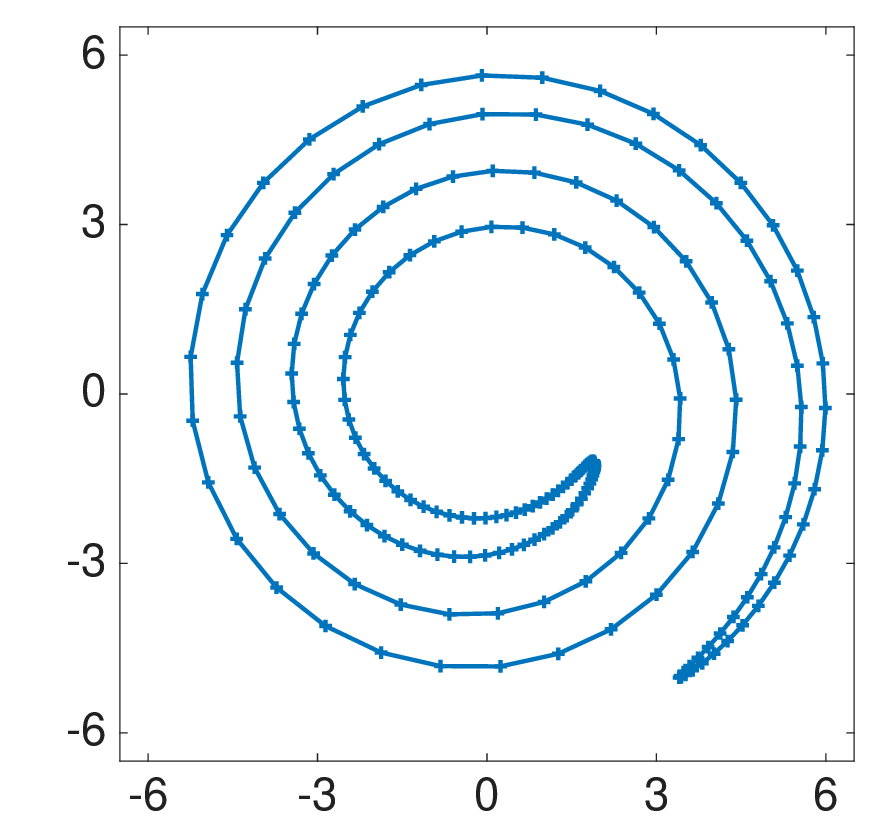}} &
\subfloat[$t=0.2$]{\includegraphics[width=\dimexpr\linewidth/3-2\tabcolsep\relax]{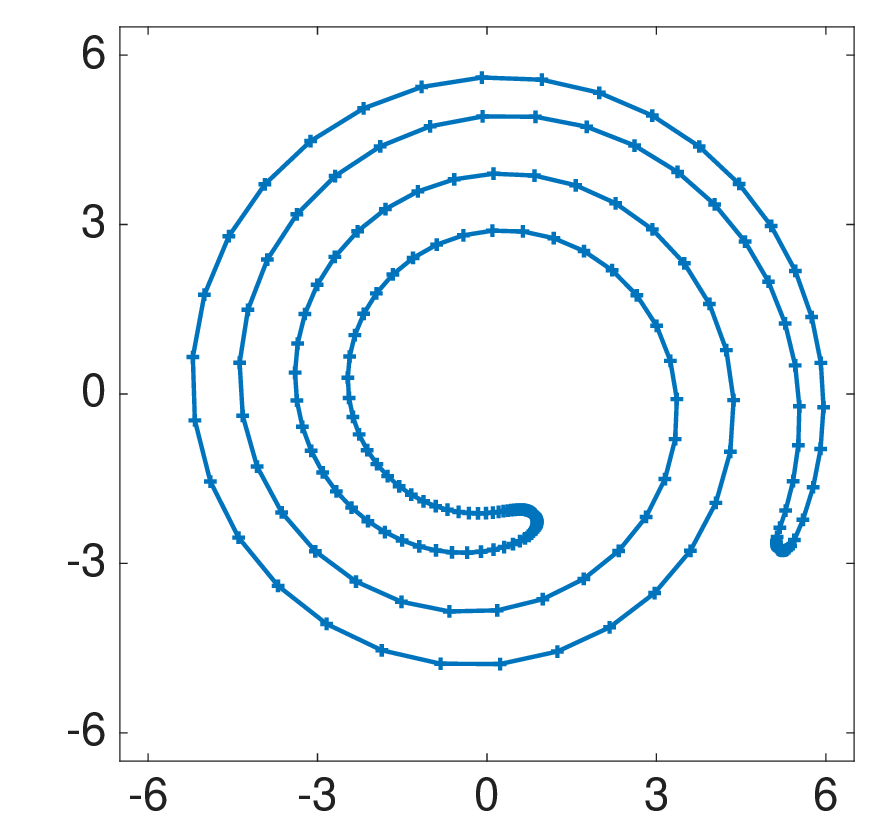}\label{fig:spiral-adaptive-t02}} &
\subfloat[$t=1$]{\includegraphics[width=\dimexpr\linewidth/3-2\tabcolsep\relax]{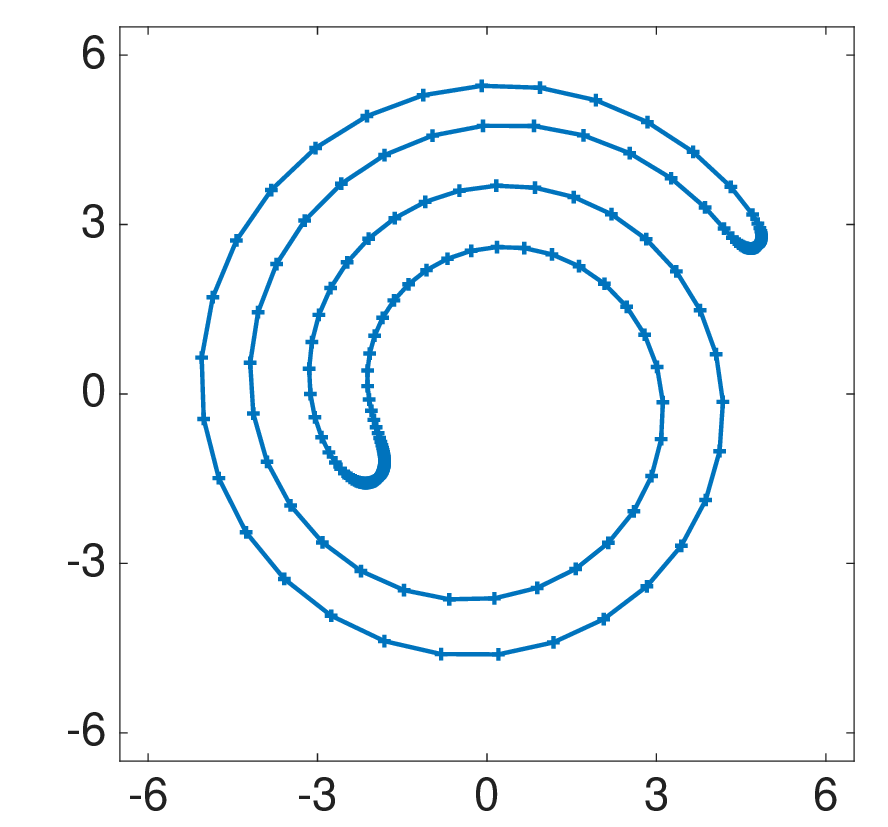}\label{fig:spiral-adaptive-t1}} \\
\multicolumn{3}{c}{\small BGN scheme} \\
\subfloat[$t=0$]{\includegraphics[width=\dimexpr\linewidth/3-2\tabcolsep\relax]{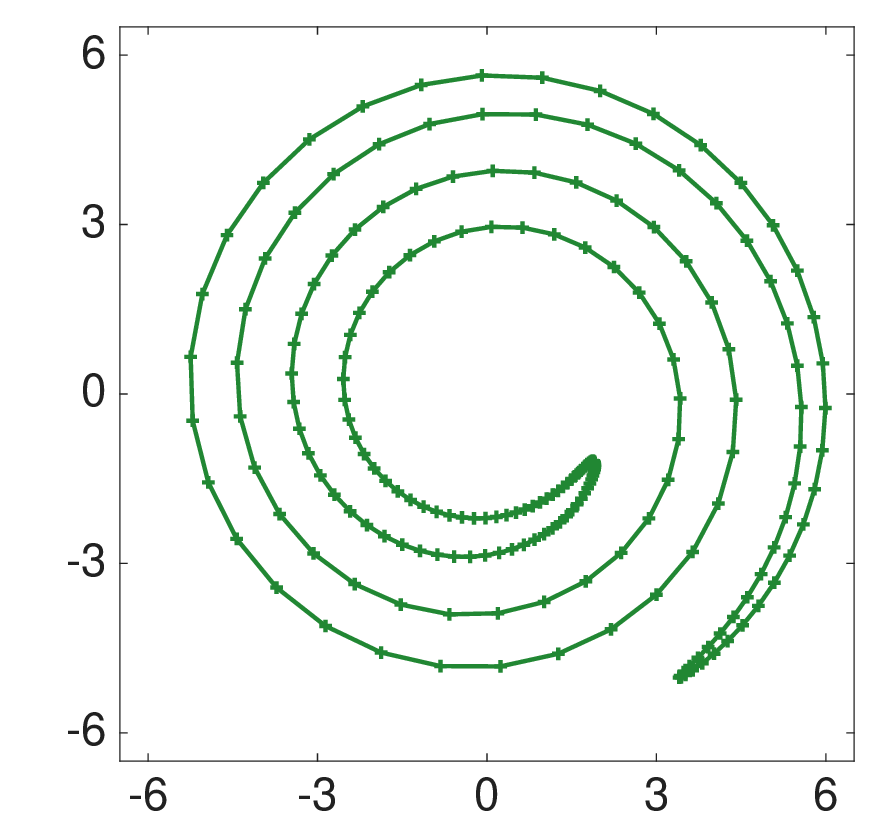}} &
\subfloat[$t=0.2$]{\includegraphics[width=\dimexpr\linewidth/3-2\tabcolsep\relax]{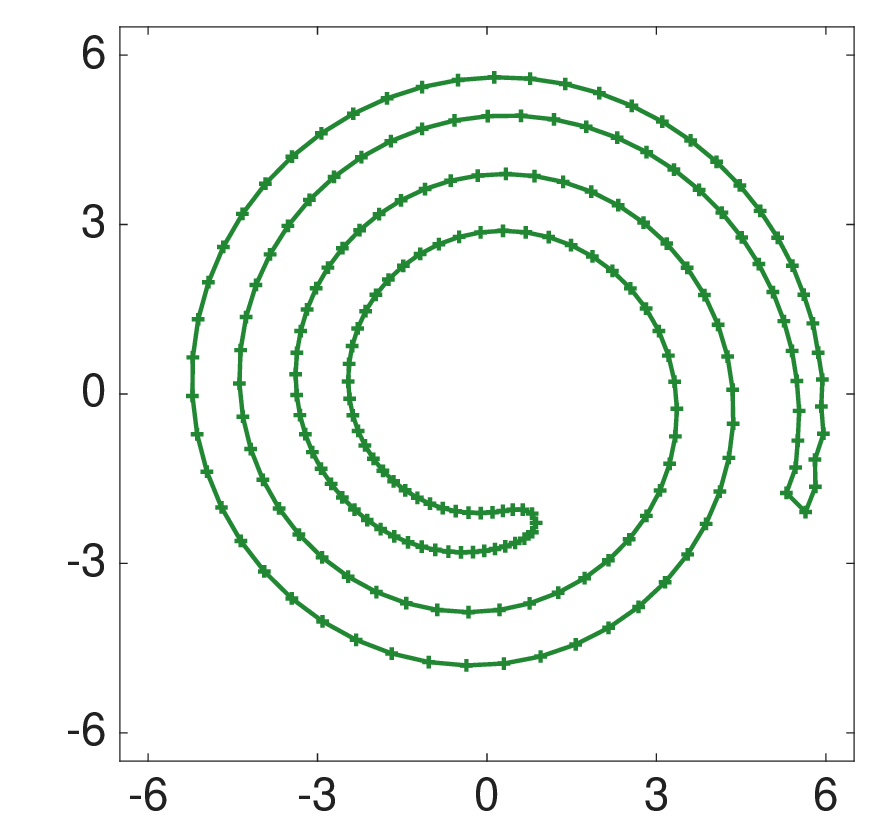}\label{fig:spiral-bgn-t02}} &
\subfloat[$t=1$]{\includegraphics[width=\dimexpr\linewidth/3-2\tabcolsep\relax]{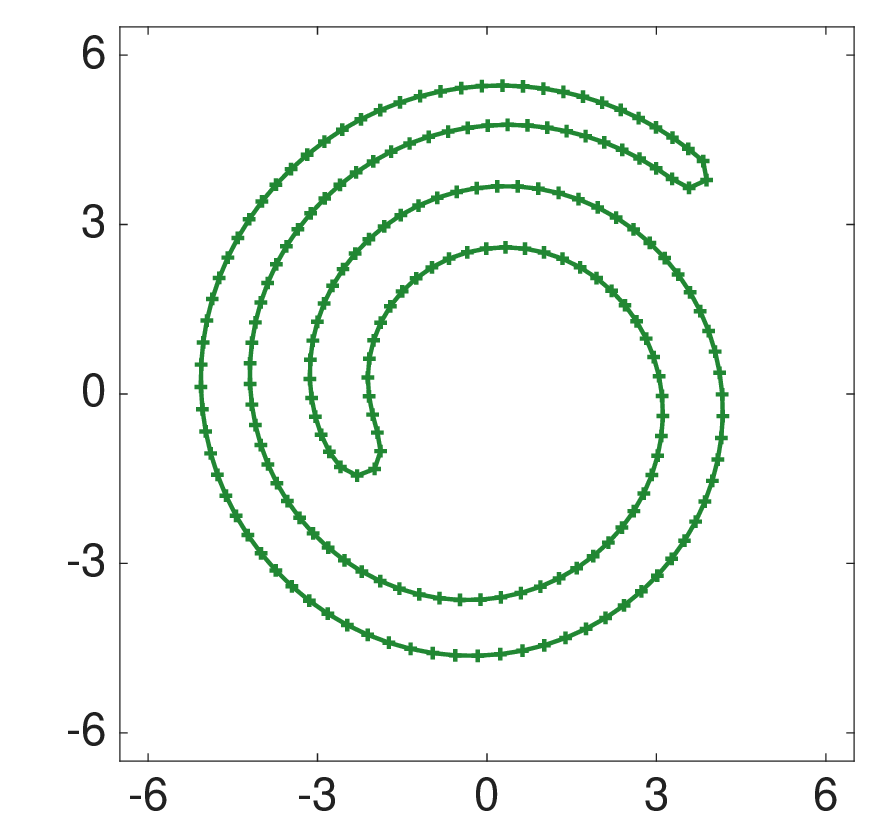}\label{fig:spiral-bgn-t1}} \\
\end{tabular}
\caption{Evolution and vertex distributions of the spiral-shaped curve using the curvature-adaptive scheme (top) and the BGN scheme (bottom) ($N=200$, $\Delta t=10^{-4}$). Plus signs mark the vertices.}
\label{fig:spiral-evolution}
\end{figure}

We simulate the early evolution over $0\leq t\leq1$ using $N=200$ and $\Delta t=10^{-4}$. Fig.~\ref{fig:spiral-evolution} shows that the curvature-adaptive scheme concentrates many vertices near both tips, where the curvature magnitude is large. At $t=1$, comparison of Fig.~\ref{fig:spiral-adaptive-t1} with Fig.~\ref{fig:spiral-bgn-t1} shows that the BGN scheme places fewer vertices near the tips, giving a less smooth polygonal representation of these regions. At $t=0.2$, Fig.~\ref{fig:spiral-bgn-t02} also shows oscillatory behavior near the outer tip for the BGN scheme. Under the same parameter settings, no such oscillations are observed for the curvature-adaptive scheme, as shown in Fig.~\ref{fig:spiral-adaptive-t02}. 

\begin{figure}[htbp]
\centering
\subfloat[Curve length and approximate discrete energy of the curvature-adaptive scheme]{%
    \includegraphics[width=0.48\linewidth]{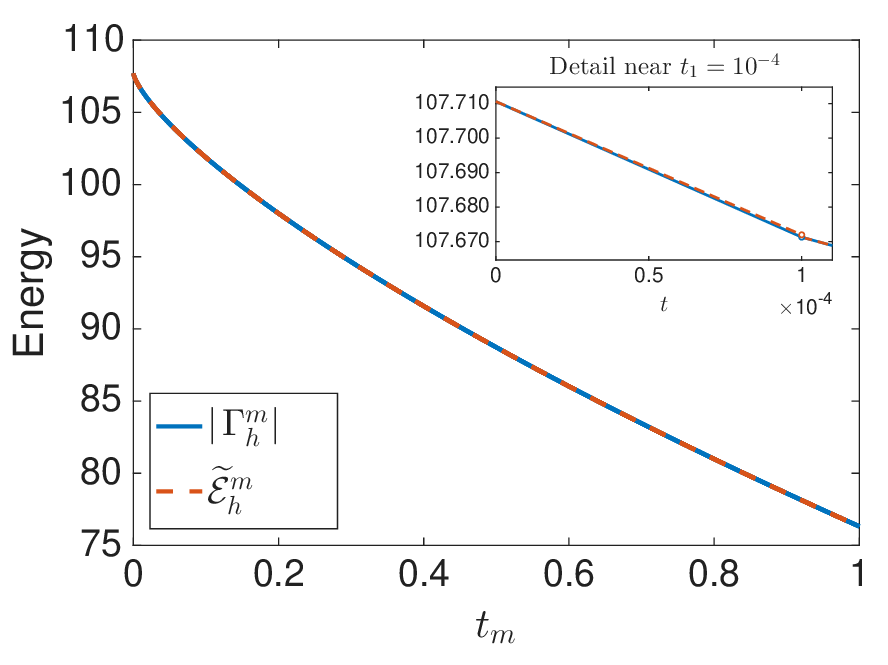}%
    \label{fig:spiral-energy}%
}%
\subfloat[Deviation from equal turning angles]{%
    \includegraphics[width=0.48\linewidth]{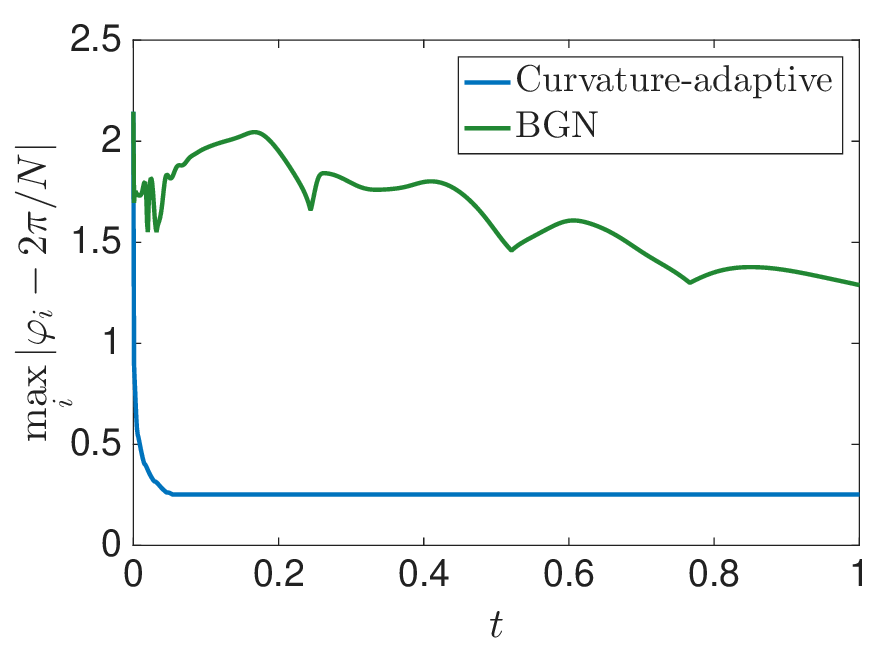}%
    \label{fig:spiral-angles}%
}
\caption{Length decay and turning-angle evolution for the spiral-shaped curve ($N=200$, $\Delta t=10^{-4}$).}
\end{figure}

Fig.~\ref{fig:spiral-energy} shows the decay of the curve length and approximate discrete energy for the curvature-adaptive scheme. Fig.~\ref{fig:spiral-angles} shows that the maximum deviation from the equal-turning-angle state $\mathdutchcal{D}_{\max}$ decreases for the curvature-adaptive scheme, indicating that the scheme promotes angular equalization. The BGN scheme develops much larger deviations during the evolution.

\section{Conclusions}

We have established a unified framework for parametric finite element methods using the Onsager principle. We first show that the Onsager principle can be used to derive different formulations of mean curvature flow. Then we show that both the Dziuk and BGN schemes can be derived by properly discretizing the energy functional and the dissipation functional in the Onsager principle. The new derivation leads to a new and more natural proof of the energy stability of both schemes.

We further derive a new linear parametric finite element scheme using the framework. We prove the well-posedness and unconditional energy stability of the new scheme. Moreover, we show that the scheme has a very attractive curvature-adaptive property: the vertices naturally concentrate in regions of large curvature magnitude. We study this property by analyzing the equidistribution of the turning angles. More precisely, we introduce a function that measures deviation from equal turning angles and prove that it is a Lyapunov function for the semidiscrete scheme. This further helps explain the curvature-adaptive behavior of our scheme. Numerical examples verify the theoretical results and show the accuracy, efficiency and robustness of the curvature-adaptive scheme~\eqref{eq:fully-discrete}. It performs much better than the BGN scheme, particularly for less regular curves and at small time steps.

The curvature-adaptive scheme extends naturally to mean curvature flow of surfaces in $\mathbb R^d$, and the same variational framework can be adapted to other geometric flows. It is also interesting to prove the convergence of the method. We leave these questions for future work.

\section*{Acknowledgments}

 The work of X. P. Wang is supported by the National Natural Science Foundation of China (NSFC) (No. 12271461), the Tianyuan project of NSFC (No. 10120260357), “1+1+1” Joint Collaboration Fund (No. 2025SF0021), and the Hetao Shenzhen-Hong Kong Science and Technology Innovation Cooperation Zone Project (No.~HZQSWS-KCCYB-2024016). The work of X. Xu is partially supported by  the NSFC projects (Nos. 12371415, 12625117) and by the Natural Science Foundation of Beijing Municipality (No. Z240001). 

 \section*{Declarations}
 During the preparation of this work, the authors used AI tools (like DeepSeek, etc.) to search literature and to improve the English writing and readability of  the paper.
\FloatBarrier

\bibliographystyle{siamplain-nolinks}
\bibliography{references}

\end{document}

%% file: ex_shared.tex
\usepackage{lipsum}
\usepackage{amsfonts}
\usepackage{graphicx}
\usepackage{epstopdf}
\usepackage{algorithmic}
\ifpdf
  \DeclareGraphicsExtensions{.eps,.pdf,.png,.jpg}
\else
  \DeclareGraphicsExtensions{.eps}
\fi

\newsiamremark{remark}{Remark}
\newsiamremark{hypothesis}{Hypothesis}
\crefname{hypothesis}{Hypothesis}{Hypotheses}
\newsiamthm{claim}{Claim}
\newsiamremark{fact}{Fact}
\crefname{fact}{Fact}{Facts}

\headers{An Onsager-Principle-based Variational Framework
}{Y. Liu, X. Wang, and X. Xu}

\title{A Curvature-Adaptive Parametric Finite Element Scheme for Mean Curvature Flow Based on the Onsager Variational Principle
}

\makeatletter
\newcommand{\authoraffiliationmarks}[1]{{\def\@makefnmark{\hbox{\@textsuperscript{\normalfont\@thefnmark}}}#1}}
\makeatother
\newcommand{\sharedaffiliationnotes}{%
  \thanks{School of Science and Engineering, The Chinese University of Hong Kong, Shenzhen, Guangdong 518172, China (\email{yiheliu1@link.cuhk.edu.cn}, \email{wangxiaoping@cuhk.edu.cn}).}%
  \thanks{Shenzhen International Center for Industrial and Applied Mathematics, Shenzhen Research Institute of Big Data, Shenzhen, Guangdong 518172, China.}%
}
\author{Yihe Liu\authoraffiliationmarks{\sharedaffiliationnotes}
\and Xiaoping Wang\authoraffiliationmarks{\footnotemark[1]\footnotemark[2]}
\and Xianmin Xu%
  \thanks{State Key Laboratory of Mathematical Sciences, Academy of Mathematics and Systems Science, Chinese Academy of Sciences, Beijing 100190, China (\email{xmxu@lsec.cc.ac.cn}).}
}

\usepackage{amsopn}
